\documentclass[12pt]{amsart}%
\usepackage[centertags]{amsmath}
\usepackage{amsmath}
\usepackage{amsthm}
\usepackage{graphicx}%
\usepackage{amsfonts}%
\usepackage{amssymb}
\usepackage{color}
\usepackage[all]{xy}
\usepackage{enumerate}
\usepackage{ulem}
\usepackage[colorlinks=true,hyperindex=true,bookmarks=true]{hyperref}
\hypersetup{
    colorlinks,
    citecolor=blue,
    filecolor=purple,
    linkcolor=red,
    urlcolor=blue
} 
\newtheorem{theorem}{Theorem}[section]
\newtheorem{corollary}[theorem]{Corollary}
\newtheorem{lemma}[theorem]{Lemma}
\newtheorem{proposition}[theorem]{Proposition}
\theoremstyle{definition}
\newtheorem{definition}[theorem]{Definition}
\theoremstyle{remark}
\newtheorem{remark}[theorem]{Remark}
\newtheorem{example}[theorem]{Example}

\numberwithin{equation}{section}
\newcommand{\ds}{\displaystyle}
\newcommand{\R}{\mathbb R}

\newcommand{\N}{\mathbb N}
\newcommand{\Z}{\mathbb Z}
\newcommand{\norm}[1]{\left\Vert#1\right\Vert}
\newcommand{\abs}[1]{\left\vert#1\right\vert}
\newcommand{\set}[2]{\left\{ #1 \,;\, #2 \right\}}
\newcommand{\eps}{\varepsilon}

\newcommand{\PS}[2]{\ll #1 \mid #2 \gg}
\newcommand{\ps}[2]{\left( #1 \mid #2 \right)}
\begin{document}

\title{A duality result for spaces of almost periodic-type functions}

\author{Philippe CIEUTAT}
%
%
\setcounter{footnote}{-1}
\renewcommand{\thefootnote}{\alph{footnote}}
\footnote{  Universit\'e Paris-Saclay, UVSQ, CNRS, Laboratoire de Math\'ematiques de Versailles, 78000, Versailles, France.  E-mail address: philippe.cieutat@uvsq.fr}

\begin{abstract} 
We establish a duality result between the spaces $\mathcal{F}(E,G)$ and $B_K(E,G)$ where $\mathcal{F}(E,G)$ is a  subset of $B_K(E,G)$,  the set of functions from  a set $E$ into  a metric space $(G,d)$ whose images are relatively compact. 
These subspaces will primarily be spaces of almost periodic-type functions.
 This duality result allows for the study  of the compactness of a subset of $\mathcal{F}(E,G)$ and the continuity of superposition operators. This result also allows for an improvement of Bochner's compactness criterion for almost periodic sequences.
\end{abstract}

%
\maketitle

\noindent
{\bf 2020 Mathematic Subject Classification:} 42A75, 43A60. 


\vskip10mm
%


\section{Introduction} 
\label{i}

We denote by $B_K(E,G)$  the set of functions defined on a set $E$ with values in a metric space $(G,d)$
whose image is relatively compact. The space $B_K(E, G)$ is equipped with the supremum metric: $d_\infty(u, v) := \sup_{x \in E} d(u(x), v(x))$. We consider   subsets $\mathcal{F}(E,G)$ of the metric  space $(B_K(E,G), d_{\infty})$.
In this work, we establish a duality result between the  spaces $\mathcal{F}(E,G)$ and $B_K(E,G)$. 
These subspaces will, for the most part, be spaces of  almost periodic-type functions or sequences.
 \vskip 1 mm
The first application of duality result is an extension of Lyusternik's theorem
 which provides a necessary and sufficient conditions for the compactness of a subset of almost periodic functions in the sense of Bohr. 
This extension makes it possible, among other things, to extend the Lyusternik's theorem to the subspaces of $\mathcal{F}(E,G)$, in particular to the subspaces of almost periodic-type functions or sequences.
\vskip 1 mm
The second application concerns Nemytskii operators (superposition operators) acting between these subspaces. This application makes it possible to establish a necessary and sufficient condition for these operators to be defined and continuous. It complements and improves upon existing results, while also providing new results for these operators on various spaces of almost periodic-type functions or sequences.
\vskip 1 mm
The third application also provides an improvement of Bochner compactness criterion for almost periodic sequences taking values in a complete metric space. The almost periodic sequences in the sense of Bohr are characterized  by means of a compactness criterion in the space of the bounded sequences. 
This extension of Bochner criterion is useful for studying the almost periodicity  of solutions to discrete dynamical systems that are not reversible. Recall that the almost periodic functions in the sense of Bohr have been characterized by Bochner by means of a compactness criterion in the space of the bounded and continuous functions \cite{Bo1, Bo2}. 
For almost periodic functions, an extension analogous to that of the sequences described above was developed in \cite{Ci1} using a different approach.
\vskip 1 mm
The question of duality has been addressed in the literature, there is a important duality
theorem of Grothendieck is well-known and extremely useful  on  precompactness in duality systems of vector spaces \cite{Gr}. 
Earlier in 1951 in the non-linear case in a paper of Kakutani,  the so-called {\it formulation of a special case of Arzela's theorem} given in \cite{K}. 
With this formulation, Kakutani gave a simple proof of the following Schauder's theorem: a bounded linear operator between Banach spaces is compact if and only if its adjoint is. Schauder's original proof is given in \cite{S} (1930). 
Also note that Bartle extends Kakutani's result in the scalar case for various topologies in \cite{Ba2}.
In a more general context of the above result of Kakutani,
in \cite{Con-Sw} Conradie and Swart show that a number of known results can be deduced from this, including a general form of the Arzela-Ascoli theorem as well as Grothendieck's duality theorem itself.
\vskip 1 mm
Our duality result follows the line of Kakutani's formulation; for this reason, we state and discuss the latter.
\begin{theorem} \cite[Theorem 1]{K}.
\label{th4}
Let $E$ and $F$ be two nonempty sets. Let $f: E\times F \to \R$ be a bounded map.
Then
the two following assertions are equivalent.
\begin{enumerate}
\item 
For every $\eps>0$, there exists a finite covering $E_1,\cdots , E_n$ of $E$ such that 
$$\sup_{i=1,\cdots,n}\,\sup_{x_{1}, x_{2}\in E_i}\,\sup_{y\in F} \abs{f(x_1,y)-f(x_2,y)}<\eps .$$
\item 
 For every $\eps>0$, there exists a finite covering $F_1,\cdots , F_m$ of $F$ such that 
$$\sup_{j=1,\cdots,m}\,\sup_{y_{1}, y_{2}\in F_j}\,\sup_{x\in E} \abs{f(x,y_1)-f(x,y_2)}<\eps .$$
\end{enumerate}
\end{theorem}
Let us denote by $\overline{f}(x):=f(x,\cdot)$ and $\underline{f}(y):=f(\cdot,y)$ the partial functions of the  map $f$. 
Remark that the map $\overline{f} : E \to B_K(F,\R)$ is well-defined since $f$ is bounded.
According to Lemma \ref{lem6} in the following section, statement (1) of Theorem \ref{th4} is equivalent to the following:
$\overline{f}(E)$ is totally bounded in the complete metric space $(B_K(F, \mathbb{R}), d_{\infty})$. It follows that $\overline{f}(E)$ is relatively compact, then $\overline{f} \in B_K(E, B_K(F, \mathbb{R}))$.
Finally this formulation by Kakutani can be write 
$$\overline{f} \in B_K(E,B_K(F,\R)) \Leftrightarrow \underline{f} \in B_K(F,B_K(E,\R))$$
for the topology of uniform convergence.
\vskip 2 mm
Our duality result, in spirit  of duality result of Kakutani, is as follows 
$$\overline{f} \in \mathcal{F}(E,B_K(F,G)) \Leftrightarrow \underline{f} \in B_K(F,\mathcal{F}(E,G))$$
where the subset $\mathcal{F}(E,G)$ of $B_K(E,G)$ satisfies appropriate assumptions.\vskip 10 mm
\vskip 5 mm
Now we give some notations and definitions that will be used.
\vskip 1 mm
$\R$, $\Z$ and $\N$ stand respectively for the real numbers, the integers and  the natural integers. 
We denote by $\R^+ := \{t\in\R  ; t\geq  0\}$ and $\N^* := \{n\in\N  ; n\geq  1\}$.
\vskip 2 mm
In the sequel, $E$ be  a nonempty set and $(G,d)$ is a metric space.
\vskip 1 mm
For $z\in G$ and $r>0$, we denote by $B(z,r)$ (respectively $\overline{B}(z,r)$), the open (respectively closed ) ball of radius $r$ centered at $z$. 
\vskip 2 mm
We denote by $B(E,G)$ the set of all  bounded functions from $E$ into $G$ equipped with the sup-distance:
$$d_{\infty}(u, v) :=\sup_{x\in E}d(u(x),v(x)) \text{ for } u, v \in B(E,G).$$
\vskip 2 mm
Recall that a subset $S$ of a metric space $(G,d)$ is said to be relatively compact  if the closure $\text{cl}\left(S\right)$ of $S$ is compact.
If a subset is $S$ relatively compact, then $S$ 
is totally bounded, that is  for all $\eps>0$, there exists a finite $\eps$-net $C\subset X$ for $S$: $C$ is finite and $S\subset \cup_{x\in C}B(x,\eps)$.
A subset is $S$ relatively compact if and only if $S$ 
is totally bounded and the subspace $(\text{cl}\left(S\right),d)$  is complete.
In our proofs, we will often use the following well-know result.
{\it Let $S$ and $F$ be two subsets of $(G,d)$ such that $S\subset F$. 
 If $S$ is relatively compact in $(G,d)$ and $F$ is closed in $(G,d)$, then $S$  is relatively compact in $(F,d)$. The converse statement holds without assumption on $F$.}
\vskip 2 mm
We  denote by $B_K(E,G)$ the subset of $B(E,G)$ consisting all functions $u\in B(E,G)$ 
that have relatively compact range $u(E)$. The $B_K(E,G)$ space is equipped with the sup-distance.
\vskip 2 mm
If $E$ be  a topological space. We denote  by $C(E,G)$ the space of all continuous functions from $E$ into $G$. 
We denote by $C_K(E,G)$ the subset of $B_K(E,G)$ defined by  $C_K(E,G) := B_K(E,G) \cap C(E,G)$. 
The space $C_K(E,G)$ is equipped with the sup-distance.
The uniform limit of a sequence of continuous functions being continuous,
the subset  $C_K(E,G)$ is closed in the metric space $(B_K(E,G),d_{\infty})$.
If $K$ is 
a compact space, then $C_K(K,G) = C(K,G)$.
We also denote by $BC(E,G)$ the space of all  bounded continuous functions  from $E$ into $G$ equipped with the sup-distance.  
When the metric space $(G,d)$ is complete, the  spaces $(B(E,G),d_{\infty})$ and $(BC(E,G),d_{\infty})$ are  complete.
 The uniform limit of a sequence of  functions of $B_K(E,G)$ has its range totally bounded, then when $(G,d)$ is complete, $(B_K(E,G),d_{\infty})$ is complete, consequently $(C_K(E,G),d_{\infty})$ is also one.
 \vskip 2 mm
If  $(G,\norm{\cdot})$ is a normed linear space, then the spaces 
$B_K(E,G)$ and $C_K(E,G)$  
 are linear subspaces of $(B(E,G),\norm{\cdot}_{\infty})$ with the sup-norm $\ds\norm{u}_{\infty} = \sup_{x\in X} \norm{u(x)}_G$.
Then the spaces $(B_K(E,G),\norm{\cdot}_{\infty})$ and $(C_K(E,G),\norm{\cdot}_{\infty})$ are Banach spaces when   $(G,\norm{\cdot})$ is also one.
\vskip 2 mm
Remark that if  $G$ is a Banach space of finite dimensional, then $B_K(E,G)=B(E,G)$ and $C_K(E,G)=BC(E,G)$.
\vskip 5 mm
We consider  $\mathcal{F}(E,G)$ a subset of $B_K(E,G)$. 
We always assume the following assumptions.
\vskip 2 mm
{\bf (H1)} {\it The subset $\mathcal{F}(E,G)$ is closed in  the metric space $(B_K(E,G),d_{\infty})$.}
\vskip 2 mm
 For $u_1 : E \to (G_1,d_1)$ and $u_2 : E \to (G_1,d_1)$  two maps, we denote  by $u:=(u_1, u_2):E\to G_1\times G_2$ the function defined by   $u(x)=(u_1(x), u_2(x))$.
\vskip 2 mm
{\bf (H2)} {\it If $u_1 \in \mathcal{F}(E,G_1)$ and  $u_2 \in \mathcal{F}(E,G_2)$, then $u:=(u_1, u_2)\in \mathcal{F}(E,G_1\times G_2)$.
}
\vskip 2 mm
{\bf (H3)} {\it Let $F : G_1 \to G_2$ be a map.
 If $u\in \mathcal{F}(E,G_1)$ and  
$F$ is continuous
 on  $\text{cl}\left(u(E)\right)$, then $F\circ u\in \mathcal{F}(E,G_2)$.}
\vskip 2 mm
\vskip 2 mm
Remarks on Hypothesis  (H3). 
\begin{enumerate}
\item 
The function $F$ is uniformly continuous on $\text{cl}\left(u(E)\right)$ since the set $\text{cl}\left(u(E)\right)$ is compact. 
\item
For all the results presented in this work, with the exception of Theorem \ref{prop3} and its Corollary \ref{prop6}, it is possible to employ a weaker assumption than (H3). More precisely, the condition that "$F$ is continuous" can be replaced by the condition that "$F$ is Lipschitz continuous".
For the sake of simplifying the presentation, we have chosen to use only assumption (H3).
\end{enumerate}
\vskip2mm
Based on the assumptions formulated above, we can derive the following properties, which will be used primarily in Section \ref{iii} and demonstrated in Section \ref{ii}.
\vskip2mm
{\bf (P1)} {\it Let $u:E\to G_1$ and $v:E\to G_2$ be two maps satisfying
\begin{equation*}
 \exists k>0 \text{ such that }\forall x_1 , x_2 \in E , \quad d_2(v(x_1),v(x_2)) \leq k d_1(u(x_1),u(x_2)) .
\end{equation*}
If  $u\in \mathcal{F}(E,G_{1})$ and  $(\text{cl}\left(v(E)\right),d_2)$ is complete, then $v\in \mathcal{F}(E,G_2)$.}
\vskip2mm
{\bf (P2)} {\it  When $(G,\norm{\cdot})$ is a normed vector space, then $\mathcal{F}(E,G)$  is a closed linear subspace of $(B_K(E,G),\norm{\cdot}_{\infty})$. In particular when $(G,\norm{\cdot})$ is a Banach space, $(\mathcal{F}(E,G),\norm{\cdot}_{\infty})$ is also one.}
\vskip2mm
{\bf (P3)} {\it Let $F$ be a closed subspace of $(G,d)$. 
If $u\in\mathcal{F}(E,G)$ and $u(E)\subset F$, then $\tilde{u}\in\mathcal{F}(E,F)$ where $\tilde{u}$ denotes  the restriction from $E$ to $F$.}
\vskip2mm
{\bf (P4)} {\it $\mathcal{F}(E,G)$ contains constant functions, i.e. $\forall z\in G$, $u_z\in\mathcal{F}(E,G)$ where $u_z(x):=z$ for each $x\in E$.}
\vskip 5 mm
We now provide examples of subspaces $\mathcal{F}(E,G)$ of the space $B_K(E,G)$ that satisfy all the hypotheses stated above.
\vskip 1mm
The space  $B_K(E,G)$ satisfies assumptions 
(H1)-(H3)
 and when $E$ is a topologic space, $C_K(E,G)$ satisfies all the assumptions made on $\mathcal{F}(E,G)$.
\vskip 1mm
 The following space $\set{u\in B_K(E,G)}{u \text{ is uniformly continuous}}$ also satisfies the same conditions.
\vskip 1mm
We present here a list of a set of almost periodic-type functions that satisfy assumptions 
(H1)-(H3),
for example
almost periodic,  almost automorphic, compact almost automorphic, asymptotically almost periodic and asymptotically almost automorphic functions.
There also exist analogous concepts for almost periodic-type sequences that satisfy the hypotheses (H1)-(H3).
Below, we provide the definitions in the order in which they will be used subsequently. In these definitions, we assume that $(G,d)$ is a complete metric space. 
Expositions of the theories concerning these sets of functions can be found in the monographs by Corduneanu \cite{Co}, Diagana \cite{Di1}, N'gu\'er\'ekata \cite{NG},    and Zaidman \cite{Za}.
\begin{definition}
\label{def2}
We denote  by $AP(\R,G)$ the space almost periodic (in the sense of Bohr) functions from $\R$ into $G$. This space is a particular case when $n=1$ of the following definition.
\end{definition}

\begin{definition}
\label{def7}
 A set $D\subset\R^n$ is said to be {\it relatively dense} in $\R^n$ if 
there exists $r>0$ such that $D\cap \overline{B}(x,r)\not=\emptyset$ for each $x\in\R^n$.
\vskip 1 mm
A continuous function $u:\R^n\to G$ is said to be {\it almost periodic} if  for each $\eps > 0$, the set of $\eps$-almost periods of $u$:
$$\mathcal{P}(u,\eps)=\set{y\in\R^n}{\sup_{x \in \mathbb{R}^n} d(u (y + x) , u (x))\leq  \eps}$$
 is relatively dense in $\R^n$.  We denote the space of all such functions by $AP(\R^n,G)$. 
\end{definition}

\begin{definition}
\label{def3}
A set $D\subset\Z$ is said to be {\it relatively dense} in $\Z$ if 
there exists $N\in\N^*$ such that $D\cap \{m, m + 1, \cdots , m + N \}\not=\emptyset$ for each $m\in\Z$.
\vskip 1 mm
A sequence $u:\Z\to G$ is said to be {\it almost periodic} if  for each $\eps > 0$, the set of $\eps$-almost periods of $u$:
$$\mathcal{P}(u,\eps)=\set{p\in\Z}{\sup_{n \in \Z} d(u (p + n) , u (n))\leq  \eps}$$
 is relatively dense in $\Z$.  We denote the space of all such sequences by $AP(\Z,G)$. 
 \end{definition}

\begin{definition}
\label{def4}
A continuous function $u:\R\to G$ is said to be {\it almost automorphic}  if 
for all sequence of real numbers
 $(t_{k}^{\prime})_{k\in\N}$ admits  a subsequence  denoted by $(t_{k})_{k\in\N}$ 
 and there exists a function $u_*:\R\to G$
 such that
\[
\forall t\in\R,\quad \underset{k\rightarrow\infty}{\lim}u(t+t_{k})  = u_*(t)\quad\text{and}\quad
\underset{k\rightarrow\infty}{\lim}u_*(t-t_{k})=u(t) .
\]
We denote the space of all such functions by $AA(\R,G)$.
\end{definition}

\begin{definition}
\label{def5}
A sequence $u:\Z\to G$ is said to be {\it almost automorphic} if
for all sequence of integers $(n_{k}^{\prime})_{k\in\N}$ admits  a subsequence  denoted by $(n_{k})_{k\in\N}$ and there exists a sequence $u_*:\Z\to G$ such that
\[
\forall p\in\Z,\quad \underset{k\rightarrow\infty}{\lim}u(p+n_{k})  = u_*(p)\quad\text{and}\quad
\underset{k\rightarrow\infty}{\lim}u_*(p-n_{k})=u(p) .
\]
We denote the space of all such sequences by $AA(\Z,G)$.
\end{definition}

\begin{definition}
\label{def6}
A continuous function $u:\R^+\to G$ is said to be {\it asymptotically almost periodic} if
if there exists  $v\in AP(\R,X)$  such that $\displaystyle\lim_{t\to\infty}d(u(t),v(t))=0$.
We denote the space of all such sequences by $AAP(\R^+,G)$. For a continuous function $u:\R^+\to G$, $u\in AAP(\R^+,G)$ is also characterized by: $\forall\eps>0$, $\exists L>0$, $\exists T>0$ such that $\forall x >0$, $\exists\tau\in [x,x+L]$, $\ds\sup_{t\geq T} d(u(t+\tau),u(t)) < \eps$. 
\end{definition}
\vskip 5 mm
Our work is organized as follows: in Section \ref{ii}, we demonstrate the properties (P1)-(P4) satisfied by the spaces $\mathcal{F}(E,G)$ under assumptions 
(H1)-(H3).
In Section \ref{iii}, we state and prove the main result: a duality result between the spaces $\mathcal{F}(E,G)$ and $B_K(E,G)$; and subsequently derive several corollaries.
In Section \ref{iv}, we state and prove a generalization of Lyusternik's theorem to the spaces $\mathcal{F}(E,G)$. Then we give some examples of applications on some space $\mathcal{F}(E,G)$ of this generalization. Then  we present a corollary of it which permits to obtain some results on the space $\mathcal{F}(E,G)$, notably a generalization of the Bochner's theorem on the space  almost periodic sequences.
In Section \ref{v}, we give necessary and sufficient conditions to obtain the continuity of Nemytskii operators (superposition operators) between subspaces of functions having a relatively compact range.
This study complements and improves upon existing results, and provides new results concerning Nemytskii operators.

\section{Properties of the space $\mathcal{F}(E,G)$}
\label{ii}

In this section, we demonstrate the properties satisfied by the subspaces $\mathcal{F}(E,G)$ of the metric space $(B_K(E,G), d_{\infty})$ under the assumptions (H1)-(H3). We begin by providing a characterization of the spaces $B_K(E,G)$ and $C_K(E,G)$ that is used in the introduction.

\begin{lemma}
\label{lem6}
Let $E$ be a nonempty set,  $(G,d)$ be a  complete metric space and $u:E\to G$ be a function. Then following assertions are satisfied:
\vskip 2 mm
{\bf i)} $u\in B_K(E,G)$  if and only if  for all $\eps>0$, there exists a finite covering $E_1,\cdots , E_n$  of $E$  such that
\begin{equation}
\label{eq3}
\sup_{j=1,\cdots,n}\,\sup_{x_1, x_2\in E_j} d\left(u(x_1),u(x_2)\right)<\eps .  
\end{equation}
\vskip 2 mm
{\bf ii)} If $E$ is a topological space, then $u\in C_K(E,G)$ if and only if for all $\eps>0$, 
\eqref{eq3} holds where the  finite covering $E_1,\cdots , E_n$ are open sets.
\end{lemma}

\begin{proof}
\vskip 2 mm
{\bf i)} If $u\in B_K(E,G)$, then $u(E)$ is totally bounded, that is for all $\eps>0$, 
there exists $\{c_1,\cdots, c_n\}\subset E$ such that $u(E)\subset \bigcup_{j=1}^nB\left(u(c_j),\frac{\eps}{2}\right)$. By setting  $E_j =u^{-1}\left(B\left(u(c_j), \frac{\eps}{2}\right)\right)$,
we obtain $E  = \bigcup_{j=1}^n E_{j}$ and \eqref{eq3}. For the converse, for each $i=1,\cdots,n$, let us choose an $c_j \in  E_j$; thus we obtain $u(E)\subset \bigcup_{j=1}^nB\left(u(c_j),\eps\right)$. Then $u(E)$ is totally bounded in the complete metric space $(G,d)$, it follows that $u\in B_K(E,G)$.
\vskip 2 mm
{\bf ii)} Fix $\eps>0$. In the previous part, we saw that if $u\in B_K(E,G)$, one could choose $E_j =u^{-1}\left(B\left(u(c_j), \frac{\eps}{2}\right)\right)$ for the finite covering of $E$. If, in addition, $u$ is continuous, then the subsets $E_j$ are open in $E$.
Conversely, suppose that  there exists a finite covering of $E$ by open sets such that \eqref{eq3} is satisfied. First from i) we have seen that $u\in B_K(E,G)$. 
Second $u$ is continuous. Indeed for $x_0\in E$,  there exists $j_0\in\{1,\cdots,n\}$ such that $x_0\in E_{j_0}$. Then  $E_{j_0}$ is an open  neighborhood of $x_0$ satisfying $\ds x\in E_{j_0}\implies d(u(x),u(x_0))\leq\eps$. The continuity of $u$ is proved since $\eps$ is any positive real number, then $u\in C_K(E,G)$.
\end{proof}

 In our results, the relative compactness of the image of a function often comes into play. For this, we will often use the following result whose proof is obvious.

\begin{lemma} \label{lem5} 
Let $(G_1,d_1)$ and $(G_2,d_2)$ be two metric spaces. 
Let $u:E\to G_1$ and $v:E\to G_2$ be two maps satisfying
\begin{equation}
\label{eq4} \exists k>0 \text{ such that }\forall x_1 , x_2 \in E , \quad d_2(v(x_1),v(x_2)) \leq k d_1(u(x_1),u(x_2)) ,
\end{equation}
 If   $u(E)$ is relatively compact in $(G_1,d_1)$ and  $(\text{cl}\left(v(E)\right),d_2)$ is complete, then $v(E)$ is relatively compact in $(G_2,d_2)$.
\end{lemma}

\begin{remark}  
Without the completeness assumption, we obtain only that $v(E)$ is totally bounded in $(G_2,d_2)$.
\end{remark}

The following lemma, which constitutes the proof of property (P1), is a generalization of Lemma \ref{lem5} to the space $\mathcal{F}(E,G)$.

\begin{lemma} \label{lem4}
In the context of Lemma \ref{lem5}, the following assertion holds.
 If  $u\in \mathcal{F}(E,G_{1})$ and  $(\text{cl}\left(v(E)\right),d_2)$ is complete, then $v\in \mathcal{F}(E,G_2)$.
\end{lemma}

\begin{proof}
From \eqref{eq4} we obtain that  $v(x_1) = v(x_2)$ if $u(x_1)=  u(x_2)$. 
It follows that  for each $y\in u(E)$, the set 
$\set{v(x)}{\exists x\in E \text{ such that }y=u(x)}$
  contains exactly one element, then there exists a
 unique map $F_1: u(E) \to \text{cl}\left(v(E)\right)$ such that $F_1 (u(x)) = v(x)$ for each $x\in E$.
From  \eqref{eq4}, we deduce  that  $F_1$  is $k$-Lipschitz continuous on $u(E)$.
Using classical extension by continuity, there exists a unique $k$-Lipschitz continuous extension $F_2 : \text{cl}\left(u(E)\right) \to \text{cl}\left(v(E)\right)$ since $(\text{cl}\left(v(E)\right),d_2)$ is complete. 
$F_2$  is extendable to $F$ from $G_1$ to $G_2$ by taking for $F(z)$ some element of $G_2$ for $z\in G_1\setminus \text{cl}\left(u(E)\right)$. Then the extension 
$F : G_1 \to \text{cl}\left(v(E)\right)\subset G_2$ is
 $k$-Lipschitz continuous on $\text{cl}\left(u(E)\right)$
 and verifies
$F\circ u = v$. The conclusion results of Hypothesis (H3).
\end{proof}

The following result is the proof of property (P2).

\begin{lemma}
\label{cor7}
When $(G,\norm{\cdot})$ is a normed vector space, then $\mathcal{F}(E,G)$  is a 
closed 
linear subspace of $(B_K(E,G),\norm{\cdot}_{\infty})$. If $(G,\norm{\cdot})$ is a Banach space, then $(\mathcal{F}(E,G),\norm{\cdot}_{\infty})$ is also one. 
\end{lemma}

\begin{proof}
Assume that $(G,\norm{\cdot})$ is a normed vector space. 
It suffices to prove that the space $\mathcal{F}(E,G)$  is linear subspace of $B_K(E,G)$, since 
the subset $\mathcal{F}(E,G)$ is 
closed
 in the metric space $(B_K(E,G),d_{\infty})$ and  the space $(B_K(E,G),\norm{\cdot}_{\infty})$  is a Banach space when   $(G,\norm{\cdot})$ is also one.
\vskip 1 mm
First, we demonstrate that $\mathcal{F}(E,G)$ is closed under addition. If $u_1$ and $u_2\in \mathcal{F}(E,G)$,  then 
from Hypothesis (H2), $u:=(u_1, u_2)\in \mathcal{F}(E,G\times G)$. Consider the bounded linear map $s:G\times G \to G$ defined by $s(z_1,z_2)= z_1 + z_1$. 
From Hypothesis (H3), $s\circ u \in \mathcal{F}(E,G)$. The conclusion results from $s\circ u = u_1 + u_2$.
\vskip 1 mm
Second, we demonstrate that $\mathcal{F}(E,G)$ is closed under scalar multiplication. Fix $\lambda\in\R$. Consider 
the bounded linear map
 $p:G\to G$ defined by $p(z)=\lambda z$. From Hypothesis (H3), $p\circ u \in \mathcal{F}(E,G)$. The conclusion results from $p\circ u = \lambda u$.
\vskip 1 mm
Then the space $\mathcal{F}(E,G)$  is linear subspace of $B_K(E,G)$.
\end{proof}

The following result is the proof of property (P3).

\begin{lemma} \label{lem9} 
Let $F$ be a closed subspace of  $(G,d)$.
If $u\in\mathcal{F}(E,G)$ and $u(E)\subset F$, then $\tilde{u}\in\mathcal{F}(E,F)$ where $\tilde{u}$ denotes  the restriction of $u$  from $E$ into $F$.
\end{lemma}

\begin{proof}
First the set $\tilde{u}(E)=u(E)$ is relatively compact in $G$ and $\tilde{u}(E)$ is include in the closed subset $F$. It follows that  $\tilde{u}(E)$ is relatively compact  in $F$, then $(\text{cl}(\tilde{u}(E)),d)$ is complete.
Second we have $d(\tilde{u}(x_1),\tilde{u}(x_2))=d(u(x_1),u(x_2))$. From Lemma \ref{lem4}, we obtain that $\tilde{u}\in\mathcal{F}(E,F)$.
\end{proof}

The following result is the proof of property (P4).

\begin{lemma} \label{lem8}
The space $\mathcal{F}(E,G)$ contains constant functions, i.e. $\forall z\in G$, $u_z\in\mathcal{F}(E,G)$ where $u_z(x):=z$ for each $x\in E$.
\end{lemma}

\begin{proof}
Fix $z_*\in G$. Let us prove that $u_{z_*}\in\mathcal{F}(E,G)$. Consider the constant function $F : G \to G$ defined by $F(z)=z_*$ for all $z\in G$. Then for some $u\in\mathcal{F}(E,G)$,  $F\circ u = u_{z_*}$. By using Hypothesis (H3), $F\circ u \in \mathcal{F}(E,G)$, then $u_{z_*}\in\mathcal{F}(E,G)$.
\end{proof}

\section{Main result}
\label{iii}

The main result is the following.
Let $E$ and $F$ be two nonempty sets and  $(G,d)$ be a metric space. Let $f: E\times F \to G$ be a map. The partial functions of the  map $f$
are denoted by $\overline{f}(x):=f(x,\cdot)$ and $\underline{f}(y):=f(\cdot,y)$.

\begin{theorem} \label{th5} 
Let $E$ and $F$ be two nonempty sets, $(G,d)$ be a metric space and $f: E\times F \to G$ be a map.
Then 
$\overline{f} \in \mathcal{F}(E,B_K(F,G)) \Leftrightarrow \underline{f} \in B_K(F,\mathcal{F}(E,G))$.  
\end{theorem}

To obtain a shorter proof, it is preferable to start by the particular case where $\mathcal{F}(E,G) = B_K(E,G)$. For reasons of symmetry there is only one implication to prove.

\begin{proposition} \label{prop1}
In the context of Theorem \ref{th5}, we have
$$\overline{f} \in B_K(E,B_K(F,G)) \Leftrightarrow \underline{f} \in B_K(F,B_K(E,G)) .$$
\end{proposition}

\begin{remark} 
The statement of Proposition \ref{prop1} is contained, in part, in \cite[Theorem 2.2]{Con-Sw}, which is formulated in a much more general setting. That result concerns total boundedness rather than relative compactness, which are two notions that do not coincide when the ambient space is not complete. It is simpler to provide a complete proof within our specific context.
\end{remark}

\begin{remark} \label{rq1}
Proposition \ref{prop1} extends to the metric case the result of Kakutani mentioned in the introduction.
\end{remark}

To proof Proposition \ref{prop1} we use the following result

\begin{lemma} \label{lem7} 
 Let $\mathcal{H}$ be a subset of $(B(E,G),d_{\infty})$ and let us denote by $\mathcal{H}(x)$ the set $\set{h(x)}{h\in \mathcal{H}}$.
If $(\text{cl}\left(\mathcal{H}(x)\right),d)$ is complete  for each $x\in E$, then  $(\text{cl}\left(\mathcal{H}\right),d_{\infty})$ is complete.
\end{lemma}

\begin{proof}[Proof of Lemma \ref{lem7}]
To establish that $(\text{cl}\left(\mathcal{H}\right),d_{\infty})$ is complete, it is sufficient to prove that any  Cauchy sequence $(h_n)_n$ with value in $\mathcal{H}$ converges. Let $(h_n)_n$  Cauchy sequence of  $(B(E,G),d_{\infty})$ with value in $\mathcal{H}$. It follows that $(h_n(x))_n$  is a Cauchy sequence of  $(G,d)$ with value in $\text{cl}(\mathcal{H}(x)$ for each $x\in E$. By assumption, the sequence  $(h_n(x))_n$ converges to $h(x)$. Then the sequence $(h_n)_n$ converges uniformly to $h$ because it is a Cauchy sequence and it converges pointwise to $h$ (see for example  \cite[8- Theorem, p. 226]{Ke}).
\end{proof}

\begin{proof}[Proof of Proposition \ref{prop1}]
We prove the direct implication, the converse will be true by symmetry.
Suppose that $\overline{f} \in B_K(E,B_K(F,G))$. 
\vskip2mm
\textbullet\
{\it We prove that $\underline{f}$ is well-defined from $F$ into $B_K(E,G)$.} 
\vskip1mm
Fix $y \in F$. We consider the $1$-Lipschitz continuous map 
 $\delta_y : B_K (F, G) \to G$ defined by $\delta_y(v) := v(y)$. 
Then  $\underline{f}(y)  \in B_K(E,G)$ since $\underline{f}(y) = \delta_y \circ \overline{f}$ and $\overline{f} \in B_K(E,B_K(F,G))$.
\vskip2mm
\textbullet\
{\it We prove that $\underline{f}(F)$ is totally bounded  in $B_K(E,G)$.} 
\vskip1mm
Fix $\eps>0$ and $y_1$, $y_2\in F$. By assumption, $\overline{f}(E)$ is relatively compact in $B_K(F,G)$. 
Then there exist $x_1, \cdots , x_n \in E$ such that for all $x \in E$, there exists $j_x=1,\cdots, n$
such that $\ds d_{\infty}(\overline{f}(x),\overline{f}(x_{j_x})) := \sup_{y\in F} d(f(x,y),f(x_{j_x},y)) \leq \frac{\eps}{4}$.
From $\ds d(f(x,y_1),f(x,y_2)) \leq$ $\ds d(f(x,y_1) , f(x_{j_x},y_{1})) + d(\overline{f}(x_{j_x})(y_1),\overline{f}(x_{j_x})(y_2)) + d(f(x_{j_x},y_2),f(x,y_2))$, we deduce that
\begin{equation*}
d_{\infty}(\underline{f}(y_1),\underline{f}(y_2)) :=\sup_{x\in E}d(f(x,y_1),f(x,y_2)) \leq  \frac{\eps}{2} + \max_{j=1,\cdots,n} d(\overline{f}(x_{j})(y_1),\overline{f}(x_{j})(y_2)) .
\end{equation*}
 Let us denote by $h=(\overline{f}(x_1), \cdots, \overline{f}(x_n)):F\to G^n$ and $d_{\infty}$  the max-distance of $G^n$.
 It follows that 
 \begin{equation}
\label{eq10}
d_{\infty}(\underline{f}(y_1),\underline{f}(y_2)) \leq \frac{\eps}{2} + d_{\infty}(h(y_1),h(y_2))
\end{equation} 
 and $h \in B_K (F, G^n)$. 
 The set $h(F)$ being totally bounded,   
there exist $y_1, \cdots , y_M \in F$ such that 
$\ds h(F) \subset \bigcup_{j=1}^{N} B_{\infty}\left(h(y_j),\frac{\eps}{2}\right)$. From \eqref{eq10}, it follows
$\ds \underline{f}(F)\subset \bigcup_{j=1}^{M} B_{\infty}(\underline{f}(y_j),\eps)$, 
then $\underline{f}(F)$ is totally bounded in $B_K(E,G)$.
\vskip2mm
\textbullet\
{\it We prove that $\underline{f}(F)$ is relatively compact  in $B_K(E,G)$.} 

\vskip1mm
For each $x\in E$, the set $\overline{f}(x)(F)$ is relatively compact in $G$  since $\overline{f} \in B_K(E,B_K(F,G))$.  Then $(\text{cl}\left(\overline{f}(x)(F)\right),d)$ is complete for each $x\in X$.
By using Lemma \ref{lem7} and $\overline{f}(x)(F) = \underline{f}(F)(x)$, we deduce that $(\text{cl}\left(\underline{f}(F)\right),d_{\infty})$ is complete. Then $\underline{f}(F)$ is relatively compact   in $B_K(E,G)$ since it is totally bounded.
\vskip2mm
We have proved that $\underline{f} \in B_K(F,B_K(E,G))$.
\end{proof}

To proof Theorem \ref{th5} we use the following result.

\begin{lemma}
\label{lem3}
Let $E$ and $F$ be two nonempty sets
and 
$(G,\norm{\cdot})$ be a Banach  space. 
Let 
$a:F\to [0,1]$ be a map
and $b\in \mathcal{F}(E,G)$. Let be the function $f:E\times F \to G$ defined by $f(x,y)=a(y)b(x)$. Then $\overline{f} \in \mathcal{F}(E,B_K(F,G))$. 
\end{lemma}

\begin{proof}[Proof of Lemma \ref{lem3}]
The following map $L:G \to B_K(F,G)$ with $Lz=a(\cdot)z$ for $z\in G$ is well-defined since $Lz(F)$ is contained in the compact set $[0,z]:=\set{\theta z}{0\leq\theta\leq 1}$. The linear map $L$ is bounded. 
From Hypothesis  (H3), we have $L \circ b  \in \mathcal{F}(E,B_K(F,G))$ since $b\in \mathcal{F}(E,G)$.
From $L \circ b (x) = a(\cdot)b(x) = \overline{f}(x)$ for $x\in E$, it follows $L \circ b = \overline{f}  \in \mathcal{F}(E,B_K(F,G))$.
\end{proof}

\begin{proof}[Proof of Theorem \ref{th5}]
\vskip 2 mm
$\Longrightarrow$
Assume that $\overline{f} \in \mathcal{F}(E,B_K(F,G))$. From Proposition \ref{prop1}, we deduce that 
$\underline{f} \in B_K(F,B_K(E,G))$.
It remains to prove that for all $y\in F$, $\underline{f}(y) \in \mathcal{F}(E,G)$
since 
$\mathcal{F}(E,G)$ is closed in $B_K(E,G)$.
Indeed for $y \in F$, we consider the $1$-Lipschitz  continuous
map
 $\delta_y : B_K(F,G) \to G$ defined by $\delta_y(v) = v(y)$. 
 By using Hypothesis  (H3), it follows that $\underline{f}(y) \in \mathcal{F}(E,G)$ since $\delta_y \circ \overline{f} = \underline{f}(y)$ and $\overline{f} \in \mathcal{F}(E,B_K(F,G))$. This completes the proof.
 \vskip 2 mm
$\Longleftarrow$ First we assume that $G$ is a Banach space which allows us to use Schauder's approximation theorem. 
In the literature, for example \cite[Remarque 1, p. 158]{Br} or \cite[Theorem 2.3, pp. 116-117]{GD}. The Schauder's approximation theorem is considered in the context of continuous functions. We require a version that does not assume continuity. 
That is why we have rewritten the proof appearing at the beginning of point 1 below, which is analogous to that in \cite[Remark 1, p. 158]{Br}.
\vskip1mm
Second, we conclude in the general case using the fact that a metric space can be isometrically embedded into a Banach space.
\vskip 2 mm
Assume that $\underline{f} \in B_K(F,\mathcal{F}(E,G))$.
\vskip2mm
{\bf 1-}
{\it We prove that $\overline{f} \in \mathcal{F}(E,B_K(F,G))$ in the particular case where 
$(G,\norm{\cdot})$ is a Banach space.} 
\vskip1mm
The space $B_K(F,G)$ is a 
Banach space since $G$ is also one.
Then by using Lemma \ref{cor7},  $\mathcal{F}(E,G)$ and $\mathcal{F}(E,B_K(F,G))$ are 
Banach spaces.
We have assumed that  $\underline{f}$ is a  function from $F$ to 
 the Banach space $\mathcal{F}(E,G)$
 that have relatively compact range. 
Then for each $n\in\N^*$, there exist $N_n\in\N^*$  and  $b^n_i \in \mathcal{F}(E,G)$ for $i=1,\cdots , N_n$  such that $\ds \underline{f}(F) \subset \bigcup_{i=1}^{N_n} B\left(b^n_i,\frac{1}{n}\right)$. By setting $\ds q_i^n(y) = \max\left(0,\frac{1}{n}-\norm{b^n_i - \underline{f}(y)}\right)$ and $\ds a^n_i(y)= \frac{q^n_i(y)}{\sum_{j=1}^{N_n}q_j^n(y)}$, the map $\ds a^n_i: F \to [0,1]$ is well-defined since $q^n_i(y)\geq 0$ and $q^n_i(y)=0 \Longleftrightarrow \underline{f}(y)\notin B(b^n_i,\frac{1}{n})$. 
From $\ds \sum_{i=1}^{N_n} a^n_i(y) = 1$ and $\ds \norm{b^n_i - \underline{f}(y)} \leq \frac{1}{n}$ for $\ds a_i^n(y)>0$,
we deduce that
\begin{equation}
\label{eq7}
\sup_{y\in F}\norm{\sum_{i=1}^{N_n} a^n_i(y)  b^n_i - \underline{f}(y)}_{\mathcal{F}(E,G)} \leq\frac{1}{n} .
\end{equation}
Let us denote by $g^n_i : E\times F\to G$ the function defined by $g^n_i(x,y)=a^n_i(y)  b^n_i(x)$ and $\ds f^n= \sum_{i=1}^{N} g^n_i$. From 
Lemma \ref{lem3}
 we have $\overline{g^n_i} \in \mathcal{F}(E,B_K(F,G))$. We have $\overline{f^n} = \sum_{i=1}^{N} \overline{g^n_i}$, then $\overline{f^n}  \in \mathcal{F}(E,B_K(F,G))$ as a finite sum in 
the vector space
$\mathcal{F}(E,B_K(F,G))$.
The approximation \eqref{eq7} is equivalent to
\begin{equation*}
\sup_{(x,y)\in E\times F}\norm{\sum_{i=1}^{N_n} a^n_i(y)  b^n_i(x) - f(x,y)}_G 
= \sup_{x\in E}\norm{\overline{f^n}(x) - \overline{f}(x)}_{C_K(F,G)}
 \leq\frac{1}{n} .
\end{equation*}
From Hypothesis (H1), the space 
$\mathcal{F}(E,B_K(F,G))$ is closed in $(B_K(E,B_K(F,G)),d_{\infty})$,
 then $\overline{f} \in \mathcal{F}(E,B_K(F,G))$ as limit of the sequence $(\overline{f^n})_n$.
\vskip2mm
{\bf 2-}
{\it We prove that $\overline{f} \in \mathcal{F}(E,B_K(F,G))$ in the general case:  $(G,d)$ is a metric space.} 
\vskip1mm
Assume that $\underline{f} \in B_K(F,\mathcal{F}(E,G))$.
Let $\mathcal{X}:=BC(G)$ be the Banach space of all bounded continuous real-valued functions on $G$ endowed with the norm $\ds\norm{u}_{\mathcal{X}}=\sup_{z\in G}\abs{u(z)}$ for $u\in \mathcal{X}$. 
Then there exists a map $\ds\phi:G\to \mathcal{X}$ such that for all $z_1$,  $z_2\in G$,
\begin{equation}
\label{eq2}
d(z_1,z_2) =\norm{\phi(z_1)-\phi(z_2)}_{\mathcal{X}} 
\end{equation}
We may choose for $\phi$ the map defined by $\phi(z)(x):=d(z,x)-d(z_0,x)$ for $x$, $z\in G$ where $z_0$ is fixed in $G$
(see for instance \cite[Theorem 4, p. 298]{Hu}).
Let us denote by $g:=\phi\circ f : E \times F \to \mathcal{X}$. 
From $\phi\circ (\underline{f}(y))(x) = \phi ( f(x,y)) = g(x,y)$, it follows  that $\underline{g}(y)=\phi\circ (\underline{f}(y))$.
By Hypothesis  (H3), 
we have $\underline{g}(y) \in \mathcal{F}(E,\mathcal{X})$ since $\underline{f}(y)\in \mathcal{F}(E,G)$.
By definition of the distance $D(\cdot,\cdot)$ of $\mathcal{F}(E,G))$ and that of the norm $N(\cdot)$ of $\mathcal{F}(E,\mathcal{X})$, we have
$\ds D(\underline{f}(y_1) , \underline{f}(y_2)) =  \sup_{x\in E} d ( f(x,y_1) , f(x,y_2) )$ and $\ds N(\underline{g}(y_1) - \underline{g}(y_2)) = \sup_{x\in E}\norm{g(x,y_1) - g(x,y_1)}_{\mathcal{X}}$
for $y_1$, $y_2\in F$. It follows from \eqref{eq2} and $g:=\phi\circ f$
\begin{equation}
\label{eq5}
N(\underline{g}(y_1) - \underline{g}(y_2)) = D(\underline{f}(y_1) , \underline{f}(y_2)) .
\end{equation}
By using Lemma \ref{lem5} on the maps $\underline{f} \in B_K(F,\mathcal{F}(E,G))$  and $\underline{g}:F\to \mathcal{F}(E,\mathcal{X})$ satisfying \eqref{eq5}, we deduce that $\underline{g} \in B_K(F,\mathcal{F}(E,\mathcal{X}))$
since $\mathcal{F}(E,\mathcal{X})$ is a Banach space.
From the part 1 of the proof we also have 
$\overline{g} \in \mathcal{F}(E,B_K(F,\mathcal{X})$ 
since $\mathcal{X}$ is a Banach space. 
From Proposition \ref{prop1}, it follows that 
$\overline{f} \in B_K(E,B_K(F,G))$.
 Then the map  $\overline{f} : E \to B_K(F,G))$ is well-defined and $\text{cl}\left(\overline{f}(E)\right)$ is a complet subspace of $B_K(F,G)$.
 For $x_1$, $x_2\in E$, in the same way as in \eqref{eq5} we prove that
\begin{equation}
\label{eq1}
N_1(\overline{g}(x_1) - \overline{g}(x_2)) = D_1(\overline{f}(x_1) , \overline{f}(x_2))  
\end{equation}
where $N_1$ is the norm of $B_K(F,\mathcal{X})$
and $D_1$ the distance of $B_K(F,G))$.
By using Lemma \ref{lem4} on the maps $\overline{g} \in \mathcal{F}(E,B_K(F,\mathcal{X}))$ and $\overline{f} : E \to B_K(F,G))$ satisfying \eqref{eq1}, we deduce that $\overline{f} \in \mathcal{F}(E,B_K(F,G))$. 
 \end{proof}

Remark that the space $C_K(E,G)$ satisfies all  assumptions made on $\mathcal{F}(E,G)$.
A direct consequence of theorem \ref{th5} is the following, obtained by using the space $C_K(E,G)$ as the space $\mathcal{F}(E,G)$ and the symmetry between $E$ and $F$.

\begin{corollary} \label{cor5}
In the context of Theorem \ref{th5}, 
 the following assertions hold.
\vskip2mm
{\bf i)} $\overline{f}\in C_K(E,B_K(F,G)) \Leftrightarrow \underline{f}\in B_K(F,C_K(E,G))$
 (if $E$ topologic space).
\vskip2mm
{\bf ii)} $\overline{f}\in B_K(E,C_K(F,G)) \Leftrightarrow \underline{f}\in C_K(F,B_K(E,G))$
  (if $F$ topologic space).
\end{corollary}

Now we give a consequence of Theorem \ref{th5} which will be used in the study of the continuity of superposition operators in Section \ref{v}.

\begin{proposition} \label{cor1} 
In the context of Theorem \ref{th5}, we assume that $F$ is a topologic space.
Then 
$\overline{f} \in \mathcal{F}(E,C_K(F,G)) \Leftrightarrow \underline{f} \in C_K(F,\mathcal{F}(E,G))$.  
\end{proposition}

\begin{proof}
{\bf i)} $\Longrightarrow$ 
Assume that $\overline{f} \in \mathcal{F}(E,C_K(F,G))$. Fix  $y \in F$. We consider the $1$-Lipschitz continuous  map 
 $\delta_y : C_K (F, G) \to G$ defined by $\delta_y(v) := v(y)$. 
By using (H3), it follows that $\delta_y \circ \overline{f} = \underline{f}(y)\in \mathcal{F}(E,G)$,  then  $\underline{f}(F)\subset \mathcal{F}(E,G)$.
From Corollary \ref{cor5}, it follows that $\underline{f} \in C_K(F,B_K(E,G))$.
Then $\underline{f}:F\to B_K(E,G)$ is continuous and $\underline{f}(F)$ is relatively  compact in $B_K(E,G)$
where $\underline{f}(F)\subset\mathcal{F}(E,G)$.
It follows that $\underline{f}(F)$ is relatively  compact in $\mathcal{F}(E,G)$ since 
$\mathcal{F}(E,G)$ is closed in $B_K(E,G)$.
 Then $\underline{f} \in C_K(F,\mathcal{F}(E,G))$.
 \vskip2mm
{\bf ii)} $\Longleftarrow$ 
Assume that $\underline{f} \in C_K(F,\mathcal{F}(E,G))$. Based on Corollary \ref{cor5} and Theorem \ref{th5}, respectively, it follows that $\overline{f} \in B_K(E,C_K(F,G))$ and $\overline{f} \in \mathcal{F}(E,B_K(F,G))$. Then $\overline{f}(E)$ is include in the 
closed subset $C_K(F,G)$ of $B_K(F,G)$
 and $\overline{f} \in \mathcal{F}(E,B_K(F,G))$.  
By using Lemma \ref{lem9}, it follows that  $\overline{f} \in \mathcal{F}(E,C_K(F,G))$.
\end{proof}

A direct consequence of Proposition \ref{cor1} is the following, obtained by using the space $C_K(E,G)$  as the space $\mathcal{F}(E,G)$.

\begin{corollary} \label{th1} 
Let $E$ and $F$ be two topologic spaces  and $(G,d)$ be a  complete metric space.  Then 
$\overline{f} \in C_K(E,C_K(F,G))$  if and only if $\underline{f} \in C_K(F,C_K(E,G))$.
\end{corollary}

In the spirit of this section, we present a result that will be used in Section \ref{v}.
Let $E$,  $F$ and $G$ be three metric spaces and $f: E\times F \to G$ be a map.
For all compact set  $K\subset F$, we denote  by  $\tilde{f}_{K}:E\to C(K,G)$ the map defined by  $\tilde{f}_K(x)=f(x,\cdot)$ for $x\in E$.

\begin{lemma}\label{lem1} 
Under the above conditions, we have the map $\tilde{f}_{K}:E\to C(K,G)$ is well-defined and continuous for all compact set  $K\subset F$ if and only if the map $f: E\times F \to G$ is continuous.
\end{lemma}

\begin{proof} 
$(\Longrightarrow)$ Assume that     $\tilde{f}_{K}:E\to C(K,G)$ is well-defined and continuous for all compact set $K\subset F$.  
Let $((x_n,y_n))_n$  be a sequence with values in $E\times F$ such that $\underset{n\rightarrow\infty}{\lim}(x_n,y_n)  = (x,y)$. Let us denotes by $K=\set{y_n}{n\in\N}\cup \{y\}$ the compact set of $F$.
From inequalities
\begin{eqnarray*}
d(f(x_n,y_n) , (f(x,y)) \leq d(f(x_n,y_n) , (f(x,y_n)) + d(f(x,y_n) , (f(x,y)) \\
\leq d(\tilde{f}_{K}(x_n),\tilde{f}_{K}(x)) + d(\tilde{f}_{K}(x)(y_n),\tilde{f}_{K}(x)(y)) , 
\end{eqnarray*}
we deduce that $\underset{n\rightarrow\infty}{\lim} d(f(x_n,y_n) , (f(x,y)) =0$ since  $\tilde{f}_{K}$ and  $\tilde{f}_{K}(x)$ are continuous. Then the map $f$ is continuous.
\vskip 2 mm
$(\Longleftarrow)$ 
Assume that $f:E\times F\to G$ is continuous. 
Let $K_E$ and $K$ be two compact sets in $E$ and $F$, respectively.
Then the     restriction $g:K_E\times K\to G$ of $f$ to the compact set $K_E\times K$ is uniformly continuous. We deduce that $\overline{g}\in C(K_E, C(K,G))$. It follows that $\tilde{f}_{K}$ is continuous on $K_E$ since $\overline{g}$ is the  restriction of $\tilde{f}_{K}$ to $K_E$.  
Then the map $\tilde{f}_{K}$  is continuous on every compact subset $K_E$ of $E$, then it is continuous on $E$ since $E$ and $C(K,G)$ are  metric spaces.
\end{proof}

\section{Conditions for the compactness of a subset of $\mathcal{F}(E,G)$ }
\label{iv}

Lyusternik's theorem
 provides a necessary and sufficient conditions for the compactness of a set of almost periodic functions in the sense of Bohr. 
This theorem, in the context of metric spaces, appears in the book of Levitan and Zhikov \cite{LZ} and is stated below (Theorem \ref{cor2}).
In this section, we state and prove a generalization of Lyusternik's theorem to the spaces $\mathcal{F}(E,G)$.
Then we give some examples  of this generalization and we present a consequence of it which permits to obtain some results on the space $\mathcal{F}(E,G)$, notably a generalization of the Bochner's theorem on the almost periodic sequences.
Before stating the Lyusternik's theorem, we recall a few concepts used in this result.
\vskip 2 mm
A subset $\mathcal{H}$ of functions from $E$ into $G$ is {\it pointwise relatively compact}  if $\mathcal{H}(x):=\set{h(x)}{h\in \mathcal{H}}$ is relatively compact in $G$ for each $x\in E$.
\vskip 1 mm
If $E$ is a topological space, a subset $\mathcal{H}$ of $C_K(E,G)$ is {\it equicontinuous}  if for all $x_0\in E$, for all $\eps>0$, there exists a neighborhood $V$ of $x_0$ such that for all $u\in \mathcal{H}$ and $x\in V$, one  has $d_G(u(x),u(x_0))\leq\eps$. 
A relatively compact subset $\mathcal{H}$ of $C_K(E,G)$ is equicontinuous, but the converse is false.
\vskip 1 mm
If $E$ is a metric space, a subset $\mathcal{H}$ of $C_K(E,G)$ is {\it uniformly equicontinuous}  if for all $\eps>0$, there exists $\delta>0$ such that $\ds d_E(x_1,x_2)\leq\delta \implies \sup_{u\in\mathcal{H}}d_G(u(x_1),u(x_2))\leq\eps$.

\begin{theorem}\cite[Lyusternik's theorem, p. 7]{LZ}.
\label{cor2}
Let $(G,d)$ be a complete metric space. Let $\mathcal{H}$ be a  subset of  $AP(\R,G)$ (notation of Definition \ref{def2}).
Then $\mathcal{H}$ is relatively compact  if and only if  the following  conditions are satisfied:
\vskip2mm
{\bf i)} $\mathcal{H}$ is pointwise relatively compact,
\vskip2mm
{\bf ii)} The set $\mathcal{H}$ is uniformly equicontinuous,
\vskip2mm
{\bf iii)}  The set $\mathcal{H}$ is equi-almost periodic, that is for all $\eps > 0$
the set
$$\set{\tau\in\R}{\sup_{t\in\R }\sup_{u \in \mathcal{H}} d(u (t + \tau) , u (t))\leq  \eps}$$
 is relatively dense in $\R$.
\end{theorem}

In the following generalization of Lyusternik's theorem on the spaces $\mathcal{F}(E,G)$, the metric space $(G,d)$ is not assumed complete.

\begin{theorem}
\label{prop4}
 Let 
  $\mathcal{H}$ be a  subset of functions from $E$ into $G$. 
\vskip2mm
{\bf i)} The map $\phi:E\to B_K(\mathcal{H},G)$ with $\phi(x):=[h\to h(x)]$ is well-defined if and only if $\mathcal{H}$ is pointwise relatively compact. In this case 
\begin{equation}
\label{eq14}
d_{B_K(\mathcal{H},G)}(\phi(x_1),\phi(x_2)) = \sup_{h\in\mathcal{H}}d(h(x_1),h(x_2)) .
\end{equation}
\vskip2mm
{\bf ii)}
$\mathcal{H}$ is relatively compact 
in $\mathcal{F}(E,G)$
 if and only if  
$\phi\in\mathcal{F}(E,B_K(\mathcal{H},G))$.
\end{theorem}

\begin{proof}
{\bf i)} The function $\phi : E \to B_K(\mathcal{H},G)$ is well-defined if and only if $\phi(x)(\mathcal{H})$ is relatively compact in $G$ for all $x\in E$. We conclude with $\phi(x)(\mathcal{H}) = \mathcal{H}(x)$.
Formula \eqref{eq14} results of the definition of $\phi$.
\vskip2mm
{\bf ii)}
We consider the function $f :E\times \mathcal{H}  \to G$  defined by $f(x,h)=h(x)$. We apply Theorem \ref{th5}. Then $\overline{f} \in \mathcal{F}(E,B_K(\mathcal{H},G)) \Leftrightarrow \underline{f} \in B_K(\mathcal{H},\mathcal{F}(E,G))$. Remark that $\overline{f} = \phi$. Then it remains to prove that 
\vskip2mm
\textbullet\
{\it  $\underline{f} \in B_K(\mathcal{H},\mathcal{F}(E,G))$ and if only if  $\mathcal{H}$ is relatively compact in $\mathcal{F}(E,G)$.}
\vskip1mm
First we have $\underline{f}(h)=h$ for each $h\in\mathcal{H}$, then $\underline{f}(\mathcal{H})=\mathcal{H}$.
Second $\underline{f} \in B_K(\mathcal{H},\mathcal{F}(E,G))$ is equivalent to the two following assertions.
\vskip1mm
1- $\underline{f}$ is well-defined: $h\in\mathcal{H} \implies \underline{f}(h)\in\mathcal{F}(E,G)$.  Then $\mathcal{H}\subset\mathcal{F}(E,G)$ since $\underline{f}(h)=h$.
\vskip1mm
2- $\underline{f}(\mathcal{H})$ is relatively compact in $\mathcal{F}(E,G)$.
With $\underline{f}(\mathcal{H})=\mathcal{H}$, we obtain the conclusion.
\end{proof}

Before providing examples of applications of this latter result, we present a consequence of Theorem \ref{prop4}.

\begin{proposition}
\label{prop5}
 Let $E$ be a nonempty set,   $(G_1,d_1)$ and 
$(G_2,d_2)$
 be two  metric spaces,  $u:E\to G_1$ be  a map and 
$\mathcal{H}$ be a  subset of functions from $E$ into $G_2$
satisfying
 \begin{equation}
\label{eq6}
d_1(u(x_1),u(x_2)) = \sup_{h\in\mathcal{H}}d_2(h(x_1),h(x_2)) \quad\text{ for all }x_1, x_2\in E.
\end{equation}
If $(G_2,d_2)$ is complete and  $\mathcal{H}$ is pointwise relatively compact,
then the following assertions are equivalent.
 \vskip2mm
{\bf i)} $u\in\mathcal{F}(E,G_1)$.
 \vskip2mm
{\bf ii)} $u\in B_K(E,G_1)$ and $\mathcal{H}\subset\mathcal{F}(E,G_2)$.
\vskip2mm
{\bf iii)}
$\mathcal{H}$ is relatively compact in $\mathcal{F}(E,G_2)$
and $({\rm cl}(u(E)),d_1)$ is complete.
\end{proposition}

\begin{proof} 
From Theorem \ref{prop4}, it follows that the map $\phi:E\to B_K(\mathcal{H},G_2)$  is well-defined and satisfies  \eqref{eq14} since $\mathcal{H}$ is pointwise relatively compact. From  \eqref{eq6} we obtain 
 \begin{equation}
\label{eq16}
d_{B_K(\mathcal{H},G_2)}(\phi(x_1),\phi(x_2)) = d_1(u(x_1),u(x_2)) .
\end{equation}
\vskip2mm
 $i)\implies ii)$ Assume that $u\in\mathcal{F}(E,G_1)$.
 It is obvious that $u\in B_K(E,G_1)$. Fix $h\in\mathcal{H}$. From \eqref{eq6}, it follows that
 $\ds d_2(h(x_1),h(x_2)) \leq d_1(u(x_1),u(x_2))$. 
 Since $(G_2,d_2)$ is complete, it follows from Lemma \ref{lem4} that $h\in\mathcal{F}(E,G_2)$, and therefore that $\mathcal{H}\subset\mathcal{F}(E,G_2)$.
 \vskip2mm
 $ii)\implies iii)$ Assume that $u\in B_K(E,G_1)$ and $\mathcal{H}\subset\mathcal{F}(E,G_2)$.
 It is obvious that $({\rm cl}(u(E)),d_1)$ is complete.
 We also have for each $h\in\mathcal{H}$, $\phi(E)(h) = h(E)$ is relatively compact since $\mathcal{H}\subset B_K(E,G_2)$. By using Lemma \ref{lem7}, it follows that $({\rm cl}(\phi(E)),d_{B_K(\mathcal{H},G_2)})$ is complete. From
Lemma \ref{lem5} and \eqref{eq16}, we deduce  that $\phi\in B_K(E,B_K(\mathcal{H},G_2))$. 
From  Theorem \ref{prop4}, we deduce that  $\mathcal{H}$ is relatively compact in $B_K(E,G_2)$. The conclusion results by        the fact that $\mathcal{H}\subset \mathcal{F}(E,G_2)$ 
and 
$\mathcal{F}(E,G_2)$ is closed in $B_K(E,G_2)$.
\vskip2mm
 $iii)\implies i)$ Assume that $\mathcal{H}$ is relatively compact in $\mathcal{F}(E,G_2)$ and  $({\rm cl}(u(E)),d_1)$ is complete.
 From Theorem \ref{prop4}, we deduce that $\phi\in \mathcal{F}(E,B_K(\mathcal{H},G_2))$.
From \eqref{eq16}, by using Lemma \ref{lem4}, it follows $u\in\mathcal{F}(E,G_1)$. 
\end{proof}

\begin{remark}
Unlike Theorem \ref{prop4}, and to some extent Proposition  \ref{prop5},
the theory of almost periodic functions requires completeness of the metric spaces $(G,d)$.
In the literature, the completeness of the metric space $(G,d)$ is used to establish the main properties of almost periodic and asymptotically almost periodic functions or sequences, notably the relative compactness of the image of an almost periodic function.
This problem also arises, though in a less critical manner for various of almost periodic-type functions. For this reason, the metric space $(G,d)$ will always be assumed to be complete in applications involving almost periodic-type functions or sequences.
\end{remark}

\subsection{Applications of Theorem \ref{prop4}}

We give a new proof of the Lyusternik's theorem by using Theorem \ref{prop4} which is direct and simpler. 
Instead to prove Theorem \ref{cor2}, we apply Theorem \ref{prop4} on the following generalization on  almost periodic functions defined on $\R^n$ which is not more complicated. In Corollary \ref{cor8}, for the sufficient condition for compactness, we assume only that $\mathcal{H}$ is equicontinuous instead uniformly equicontinuous.

\begin{corollary}
\label{cor8}
Let $(G,d)$ be a complete metric space and 
$\mathcal{H}$ be a  subset of functions from $\R^n$ into $G$.
\begin{enumerate}
\item 
Then $\mathcal{H}$ is relatively compact 
in $AP(\R^n,G)$ (notation of Definition \ref{def7})
 if and only if  the following  conditions are satisfied:
\vskip2mm
{\bf i)} $\mathcal{H}$ is pointwise relatively compact,
\vskip2mm
{\bf ii)} The set $\mathcal{H}$ is equicontinuous,
\vskip2mm
{\bf iii)}  The set $\mathcal{H}$ is equi-almost periodic, that is for all $\eps > 0$
the set
$$\set{y\in\R^n}{\sup_{x\in\R^n }\sup_{u \in \mathcal{H}} d(u (x + y) , u (x))\leq  \eps}\quad\text{is relatively dense in }\R^n .$$
\vskip2mm
\item
If $\mathcal{H}$ is relatively compact in $AP(\R^n,G)$, then $\mathcal{H}$ is
uniformly equicontinuous.
\end{enumerate}
\end{corollary}

\begin{proof}
{\it (1)} 
We apply Theorem \ref{prop4} 
on the space $AP(\R^n,G)$. 
It follows that  $\mathcal{H}$ is relatively compact
in $AP(\R^n,G)$
 if and only if $\phi\in AP(\R^n,B_K(\mathcal{H},G))$.
Then $\mathcal{H}$ is relatively compact
 if and only if  
$\mathcal{H}$ is pointwise relatively compact and the map $\phi:\R^n\to B_K(\mathcal{H},G)$ is almost periodic. By definition, $\phi$ is almost periodic if and only if $\phi$ is continuous and the set
$\ds \set{y\in\R^n}{\sup_{x \in \mathbb{R}^n} d_{C_K(\mathcal{H},G))}(\phi (x + y) , \phi (x))\leq  \eps}$
 is relatively dense in $\R^n$. 
From \eqref{eq14}
 we deduce that $\phi$ is almost periodic if and only if $\mathcal{H}$ 
is equicontinuous and equi-almost periodic.
Then $\mathcal{H}$ is relatively compact in $AP(\R^n,G)$ if and only if
$\mathcal{H}$ is pointwise relatively compact, equicontinuous and equi-almost periodic.
\vskip2mm
{\it (2)} From {\it (1)}, the map $\phi:\R^n\to B_K(\mathcal{H},G)$ is almost periodic,   then $\phi$ is uniformly continuous \cite[Proposition 6, p. 75]{Za}.
 From \eqref{eq14}, we deduce that $\mathcal{H}$ is  uniformly equicontinuous. 
\end{proof}

To end on the  almost periodicity, we give an example of result of type Lyusternik's theorem on the  almost periodic sequences. The proof is similar to that Corollary \ref{cor8}.

\begin{corollary}
Let $(G,d)$ be a complete metric space and 
$\mathcal{H}$ be a  subset of sequences from $\Z$ into $G$.
Then $\mathcal{H}$ is relatively compact in $AP(\Z,G)$ (notation of Definition \ref{def3}) if and only if  the following conditions are satisfied:
\vskip2mm
{\bf i)} $\mathcal{H}$ is pointwise relatively compact,
\vskip2mm
{\bf ii)} The set $\mathcal{H}$ is equi-almost periodic, that is for all $\eps > 0$
the set
$$\set{p\in\R^n}{\sup_{n\in\Z }\sup_{u \in \mathcal{H}} d(u (n + p) , u (n))\leq  \eps}\quad\text{is relatively dense in }\Z .$$
\vskip2mm
\end{corollary}

We give an example of result of type Lyusternik's theorem on the  asymptotically almost periodic functions. Using Theorem \ref{prop4} yields the result directly, unlike a classical proof, inspired by the one for the Lyusternik's theorem, which is highly technical.
The proof is similar to that Corollary \ref{cor8} by using the characterization of $AAP(\R^+,G)$  given in Definition \ref{def6}.

\begin{corollary}
Let $(G,d)$ be a complete metric space and 
$\mathcal{H}$ be a  subset of sequences from $\Z$ into $G$.
Then $\mathcal{H}$ is relatively compact in $AAP(\R^+,G)$ (notation of Definition \ref{def6}) if and only if  the following conditions are satisfied:
\vskip2mm
{\bf i)} $\mathcal{H}$ is pointwise relatively compact,
\vskip2mm
{\bf ii)} The set $\mathcal{H}$ is equicontinuous,
\vskip2mm
{\bf iii)} The set $\mathcal{H}$ is equi-asymptotically almost periodic, that is 
$\forall\eps>0$, $\exists L>0$, $\exists T>0$ such that $\forall x \geq 0$, $\exists\tau\in [x,x+L]$, $\ds\sup_{u\in\mathcal{H}}\sup_{t\geq T} d(u(t+\tau),u(t)) < \eps$. 
\end{corollary}

From Theorem \ref{prop4} , we can deduce a new result of type Lyusternik's theorem on the space of   almost automorphic functions.

\begin{corollary}
\label{cor3}
Let $(G,d)$ be a complete metric space and 
$\mathcal{H}$ be a  subset of functions from $\R$ into $G$.
Then $\mathcal{H}$ is relatively compact in $AA(\R,G)$ (notation of Definition \ref{def4})  if and only if  the following  conditions are satisfied:
\vskip2mm
{\bf i)} $\mathcal{H}$ is pointwise relatively compact,
\vskip2mm
{\bf ii)} The set $\mathcal{H}$ is equicontinuous,
\vskip2mm
{\bf iii)} The set $\mathcal{H}$ is equi-almost automorphic, that is  if  for all sequence of real numbers $(t_{n}^{\prime})_{n\in\N}$ admits  a subsequence  denoted by $(t_{n})_{n\in\N}$ and for all $u\in\mathcal{H}$ there exists a map $u_*:\R\to G$ such that
\begin{equation}
\label{eq15}
\forall t\in\R,\quad \underset{n\rightarrow\infty}{\lim}\sup_{u\in\mathcal{H}}d(u(t+t_{n})  , u_*(t))=0\quad\text{and}\quad
\underset{n\rightarrow\infty}{\lim}\sup_{u\in\mathcal{H}}d(u_*(t-t_{n})  , u(t))=0 .
\end{equation}
\end{corollary}

\begin{proof}
The proof is similar to that of Corollary \ref{cor8} by using Theorem \ref{prop4}. 
It follows that  $\mathcal{H}$ is relatively compact  in $AA(\R,G)$ if and only if $\phi\in AA(\R,B_K(\mathcal{H},G))$.
Then $\mathcal{H}$ is relatively compact if and only if  $\mathcal{H}$ is pointwise relatively compact
 and the map $\phi:E\to B_K(\mathcal{H},G)$ is almost automorphic. By definition, $\phi$ is almost automorphic if and only if $\phi$ is  continuous and 
  \begin{equation}
\label{eq12}
\left\{
\begin{array}
[c]{l}
\text{ all sequence } (t_{n}^{\prime})_{n\in\N} \text{ admits  a subsequence }  (t_{n})_{n\in\N}  \\
\text{ \ \ \ \ \ \ \ \ \ \ \ \ \ \ \ \ \ \ \ \ \ }\\
\text{ and there exists a map  }  \phi_*:\R\to B_K(\mathcal{H},G)) \text{ such that } \\
\text{ \ \ \ \ \ \ \ \ \ \ \ \ \ \ \ \ \ \ \ \ \ }\\
\forall t\in\R,\quad \underset{n\rightarrow\infty}{\lim}d_{\infty}(\phi(t+t_{n})  , \phi_*(t))=0\text{ and }
\underset{n\rightarrow\infty}{\lim}d_{\infty}(\phi_*(t-t_{n})  , \phi(t))=0 .
\end{array}
\right.  \end{equation}
From \eqref{eq14}, we deduce that $\phi$ is continuous if and only if $\mathcal{H}$ is equicontinuous.
Let $\phi_*$ be a map from $\R$ into $B_K(\mathcal{H},G))$.
From $\ds \phi(t)(u)=u(t)$ for $u\in\mathcal{H}$, we obtain
\begin{equation}
\label{eq13}
d_{\infty}(\phi(t_1)  , \phi_*(t_2)) = \sup_{u\in\mathcal{H}}d(u(t_1),\phi_*(t_2)(u)) .
\end{equation}
From \eqref{eq13}, we deduce that \eqref{eq12} implies that $\mathcal{H}$ is equi-almost automorphic by setting $u_*(t)=\phi_*(t)(u)$. Reciprocally assume that $\mathcal{H}$ is equi-almost automorphic. Let us denotes by $\phi_*(t):\mathcal{H}\to G$ the map defined by $\phi_*(t):=[u\to u_*(t)]$ for $t\in\R$.
From the equality $\ds d(\phi(t+t_n)(u),\phi_*(t)(u))= d(u(t+t_n),u_*(t))$ and the first limit in \eqref{eq15}, it follows that   $\ds \underset{n\rightarrow\infty}{\lim}\sup_{u\in\mathcal{H}}d(\phi(t+t_n)(u),\phi_*(t)(u))= 0$ where $\phi(t+t_n)\in B_K(\mathcal{H},G)$. The uniform limit of a sequence of bounded functions being bounded and the space $B_K(\mathcal{H},G)$ is closed in the complete metric space $(B(\mathcal{H},G),d_{\infty})$ when $G$ is also one, then $\phi_*(t)\in B_K(\mathcal{H},G)$.
By help of  \eqref{eq13}, we deduce that if  $\mathcal{H}$ is equi-almost automorphic, then \eqref{eq12} holds.
Then $\mathcal{H}$ is relatively compact in $AA(\R,G)$ if and only if
$\mathcal{H}$ is pointwise relatively compact, equicontinuous and equi-almost automorphic.
\end{proof}

To end on the  almost automorphy, we give an example of result of type Lyusternik's theorem on the  almost automorphic sequences. The proof is similar to that Corollary \ref{cor3}.

\begin{corollary}
Let $(G,d)$ be a complete metric space and 
$\mathcal{H}$ be a  subset of sequences from $\Z$ into $G$.
Then $\mathcal{H}$ is relatively compact in $AA(\Z,G)$  (notation of Definition \ref{def5}). if and only if  the following conditions are satisfied:
\vskip2mm
{\bf i)} $\mathcal{H}$ is pointwise relatively compact,
\vskip2mm
{\bf ii)} The set $\mathcal{H}$ is equi-almost automorphic, that is  if  for all sequence of integer numbers $(k_{n}^{\prime})_{n\in\N}$ admits  a subsequence  denoted by $(k_{n})_{n\in\N}$ and for all $u\in\mathcal{H}$ there exists a sequence $\ds (u_*(p))_{p\in\Z}$ with values in $G$ such that
\begin{equation*}
\forall p\in\Z,\quad \underset{n\rightarrow\infty}{\lim}\sup_{u\in\mathcal{H}}d(u(p+k_{n})  , u_*(p))=0\quad\text{and}\quad
\underset{n\rightarrow\infty}{\lim}\sup_{u\in\mathcal{H}}d(u_*(p-k_{n})  , u(p))=0 .
\end{equation*}
\end{corollary}

Based on Theorem \ref{prop4}, we offer a new, direct, and simpler proof of a result that can be found in an article by Ruess and Summers \cite[Theorem 1.4]{RS2}. The following result is a slightly different version of the one presented by Ruess and Summers; we will provide further details on this in Remark \ref{rq2}.

\begin{corollary}  \label{cor4}
Let $E$ be a topological space and $(G,d)$ be a complete metric space. Let $\mathcal{H}$ be a  subset of functions from $E$ into $G$. 
Then $\mathcal{H}$ is relatively compact in $C_K(E,G)$ if and only if  the following two conditions are satisfied:
\vskip2mm
{\bf i)} 
$\mathcal{H}$ is pointwise relatively compact,
\vskip2mm
{\bf ii)} For all $\eps>0$, there exists a finite covering of open sets $E_1,\cdots , E_n$  of $E$  such that 
\begin{equation}
\label{eq11}
\sup_{j=1,\cdots,n}\,\sup_{x_1, x_2\in E_j} \,\sup_{u\in\mathcal{H}}d\left(u(x_1),u(x_2)\right)<\eps .\end{equation}
\end{corollary}

\begin{proof}
We apply Theorem \ref{prop4} on the space $C_K(E,G)$. 
It follows that  $\mathcal{H}$ is relatively compact in  $C_K(E,G)$ if and only if  $\phi\in C_K(E,B_K(\mathcal{H},G))$. 
Then $\mathcal{H}$ is relatively compact if and only if  
$\mathcal{H}$ is pointwise relatively compact and the map $\phi:E\to B_K(\mathcal{H},G)$ is continuous and  has a relatively compact image.
From Lemma \ref{lem6}, for all $\eps>0$, there exists a finite covering of open sets $E_1,\cdots , E_n$  of $E$  such that 
$\ds\sup_{j=1,\cdots,n}\,\sup_{x_1, x_2\in E_j} d\left(\phi(x_1),\phi(x_2)\right)<\eps$.  
From \eqref{eq14} we obtain \eqref{eq11}.
\end{proof}

\begin{remark} \label{rq2}
The result found in \cite[Theorem 1.4]{RS2} corresponds to Corollary \ref{cor4},
with the difference that the sets $E_1, \dots, E_n$ appearing in condition ii) are not necessarily open, and the set $\mathcal{H}$ is assumed to be a subset of $C_K(E,G)$. 
To obtain the results from Ruess and Summers using ours, it suffices to show that ii), without the assumption that the subsets $E_i$ are open, implies that $\mathcal{H}$ is relatively compact in $C_K(E,G)$. For that
we applies Theorem \ref{prop4} to the space $B_K(E,G)$, which shows that $\mathcal{H}$ is relatively compact in $B_K(E,G)$.
To conclude, we use the fact that $\mathcal{H}$ is contained in $C_K(E,G)$, which is itself closed in $B_K(E,G)$.
\end{remark}

\subsection{Applications of Proposition \ref{prop5}}

Let $(X,\norm{\cdot})$ be 
a normed vector space
 and  $(X^*,\norm{\cdot}_*)$ be the dual space. As usual, for given $x^*\in X^*$ and $x\in X$, we write $\ps{x*}{x}$ instead $x^*(x)$. 
Let us denote by $B_*:=\set{x^*\in X^*}{\norm{x^*}_*\leq 1}$.

\begin{corollary} 
\label{cor6}
Let $T$ be a nonempty set and $(X,\norm{\cdot})$ be 
a normed vector space. 
 Let $u:T\to X$ be a map.
 Then the following assertions are equivalent.
 \vskip2mm
{\bf i)} $u\in \mathcal{F}(T,X)$. 
 \vskip2mm
{\bf ii)} For all $x^*\in X^*$, $x^*\circ u \in\mathcal{F}(T,\R)$ and $u(T)$ is relatively compact  in $X$. 
 \vskip2mm
{\bf iii)} The set $\set{x^*\circ u}{x^*\in B_*}$ is relatively compact in $\mathcal{F}(T,\R)$
and $({\rm cl}(u(T)),\norm{\cdot})$ is complete.
\end{corollary}

\begin{proof} 
Let us denote by $\ds \mathcal{H}:=\set{x^*\circ u}{x^*\in B_*}$.
 Remark that $\ds \mathcal{H} \subset \mathcal{F}(T,\R)$ is equivalent to the assumption $x^*\circ u \in\mathcal{F}(T,\R)$ for all $x^*\in X^*$ since $\mathcal{F}(T,\R)$ is a vector space.
The set $\mathcal{H}$ is pointwise relatively compact in $\R$, since 
$\mathcal{H}(t)$ is a bounded subset of $\R$ for each $t\in T$.
By using
$\ds\norm{x} =\sup_{x^*\in B_*}\abs{\ps{x*}{x}}$ \cite[Corollary 1.4, p. 4]{Br}, we obtain 
$\ds\norm{u(t_1)-u(t_2)} = \sup_{x^*\in B_*}\abs{\ps{x*}{u(t_1)-u(t_2)}}$.
The conclusion results of Proposition \ref{prop5} where $E=T$, $G_1=X$ and $G_2 = \R$.
\end{proof}

We give some examples on Corollary \ref{cor6}. First by using the space $C_K(T,X)$ (or, respectively,  $\{u\in B_K(\R,G) \mid u \text{ is uniformly continuous}\}$),
 which yields the following classical result. It is cited, for example, in \cite[Proposition 2, p. 2]{Za} (or, respectively, \cite[Proposition 4, p. 4]{Za}) when $T=\R$ and $X$ is a Banach space.

\begin{example} 
Let $T$ be a topological space  and $(X,\norm{\cdot})$ be 
a normed vector space. Let $u:T\to X$ be a map such that $u(T)$ is relatively compact  in $X$.
\begin{enumerate}
\item 
 Then $u$ is continuous if and only if $u$ is weakly continuous, that is for all $x^*\in X^*$, the numerical valued function $x^*\circ u$ is continuous.
 \item 
If $T$ si a metric space, then $u$ is uniformly continuous if and only if $u$ is weakly uniformly continuous, that is for all $x^*\in X^*$, the numerical valued function $x^*\circ u$ is uniformly continuous.
\end{enumerate}
\end{example}

Second by using the space $AP(\R,X)$ (notation of Definition \ref{def2}),
 which yields the following classical result. It is cited, for example, in \cite[Theorem 6.18, p. 160]{Co}.

\begin{example} 
\label{ex3}
Let  $(X,\norm{\cdot})$ be 
a Banach space. 
 Let $u:\R\to X$ be a map.
 Then the following assertions are equivalent.
 \vskip2mm
{\bf i)} $u\in AP(\R,X)$. 
 \vskip2mm
{\bf ii)} $u(T)$ is relatively compact  in $X$ and $u$ is weakly almost periodic, that is $x^*\circ u \in AP(\R,\R)$ for all $x^*\in X^*$.
\end{example}

Corollary \ref{cor6} for the space $AA(\mathbb{R},X)$ (notation of Definition \ref{def4}) constitutes a slight improvement over the classical result, for instance in \cite[Theorem 2.7, p. 22]{NG} or \cite[Proposition1, p. 68]{Za}.

\begin{corollary} 
Let  $(X,\norm{\cdot})$ be 
a Banach space. 
 Let $u:\R\to X$ be a map.
 Then the following assertions are equivalent.
 \vskip2mm
{\bf i)} $u\in AA(\R,X)$. 
 \vskip2mm
{\bf ii)} $u(T)$ is relatively compact  in $X$ and   $x^*\circ u \in AA(\R,\R)$ for all $x^*\in X^*$.
\end{corollary}

\begin{remark} 
In the literature, instead of ii), the notion of weak almost automorphy is used.
A weakly continuous function $u:\R\to X$ is said to be {\it weakly almost automorphic} if, for every sequence of real numbers, $(t_{k}^{\prime})_{k\in\N}$ admits  a subsequence  denoted by $(t_{k})_{k\in\N}$ 
 and 
there exists a function $u_*:\R\to G$
 such that
\[
\forall t\in\R,\quad \underset{k\rightarrow\infty}{\lim}\ps{x^*}{u(t+t_{k})}  = \ps{x^*}{u_*(t)}\quad\text{and}\quad
\underset{k\rightarrow\infty}{\lim}\ps{x^*}{u_*(t-t_{k})}=\ps{x^*}{u(t)} .
\]
It is evident that a weakly almost automorphic function satisfies $x^*\circ u \in AA(\R,\R)$ for all $x^*\in X^*$, but the converse is false.
\end{remark}

Corollary \ref{cor6}, applied to the space $B_K(T,X)$, allows for a simple proof of a result analogous to that of Phillips \cite[Theorem 3.1]{Ph}. For that we consider $T\subset X$ and for $x^*\in X^*$, we denote by  $x^*_{/T}$ the restriction of $x^*$  from $T$ into $\R$. 
The map
$L:X^*\to B(T,\R)$ with $Lx^* = x^*_{/T}$ is well-defined if for all $x^*\in X^*$, $\ds\sup_{x\in S}\abs{\PS{x^*}{x}}<+\infty$. 
Then $L$ is  well-defined if and only if $T$ is bounded in $X$, this is a consequence of the uniform boundedness theorem.
In this case, $L$ is a bounded linear mapping. $L$ is said to be {\it compact} if $L(B_*)$ is relatively compact. By using Corollary \ref{cor6} the space $B_K(T,X)$ and on $u$ the canonical injection from $T$ into $X$, we deduce the following.

\begin{example} 
\label{ex2}
Let $(X,\norm{\cdot})$ be  a Banach space space and $T$ be a bounded subset of $X$. Then the set $T$ is relatively compact in $X$ if and only if the bounded linear mapping $L$ is compact.
\end{example}

\begin{remark} 
Phillips initial result involves a manifold $\Gamma$ in $X^*$ to be a closed linear subset of $X^*$ such that $\ds\norm{x} =\sup\set{\abs{\ps{x*}{x}}}{x^*\in B_*\cap\Gamma}$. This result can be derived by using Proposition \ref{prop5} with $\mathcal{H}=\set{x^*_{/T}}{x^*\in B_*\cap\Gamma}$ and $u$ the canonical injection from $T$ into $X$.
The result stated in example \ref{ex2} is the one that appears in Corduneanu's book \cite{Co}, where it is used on two occasions: to establish example \ref{ex3} and to demonstrate the approximation of an almost periodic function by a trigonometric polynomial.
\end{remark}

Now we give an improvement of Bochner's criterion on the almost periodic sequences by using Proposition \ref{prop5}. 
This extension of Bochner's criterion (Theorem \ref{th2}), applicable  to sequences taking values in a given 
complete metric space, is useful for studying the almost-periodicity of solutions to discrete dynamical systems that are not reversible.
We will present an application in Example \ref{ex1}. 
For $p\in\Z$, we define the translation operator $T_p : B(\Z,G) \to B(\Z,G)$ by $T_{p}u(n) = u(p+n)$ for  $u\in B(\Z,G)$ and $n \in\Z$. 
 An almost periodic sequence (Definition \ref{def3}) is also characterized by the Bochner's criterion whose statement is the following. 
 Let be  $u\in B(\Z,G)$. Then the sequence $u$ is almost periodic ($u\in AP(\Z,G)$) if and only if 
the set $\set{T_{p}u }{p \in\Z}$  is relatively compact in $(B(\Z,G), d_{\infty})$.
The Bochner's criterion for sequences
which can be found in Corduneanu’s book \cite[Theorem 1.26, p. 45]{Co} for the numerical case ($G=\R$) and  in Zhang's book \cite[Theorem 7.2, p. 79]{Zh} when $G$ is a  Banach space.
The proof presented in \cite{Zh}, within the framework of a Banach space, can easily be generalized to complete metric spaces. We need to introduce the restriction operator $R : B(\Z,G) \to B(\N,G)$ defined by $R(u)(n) := u(n)$ for  $u\in B(\Z,G)$ and $n \in\N$.

\begin{theorem} 
\label{th2}
Let $(G,d)$ be a complete metric space.
For $u \in B(\Z,G)$, the following statements are equivalent.
\vskip 2 mm
{\bf i)} $u \in AP(\Z,G)$.
\vskip 2 mm
{\bf ii)} The set $\set{T_{p}u }{p\in\N}$  is relatively compact in $(B(\Z,G), d_{\infty})$.
\vskip 2 mm
{\bf iii)} The set $\set{R(T_{p}u) }{p\in\Z}$  is relatively compact in $(B(\N,G), d_{\infty})$.
\end{theorem}

\begin{remark} 
For almost periodic function in the sense of Bohr defined on $\R$ (cf. Definition \ref{def2}) a similar result is established by different way in \cite[Theorem 3.1]{Ci1}. 
The almost periodic functions in the sense of Bohr have been characterized by Bochner by means of a compactness criterion  in the space of the bounded and continuous functions \cite{Bo1, Bo2}.
This extension given in \cite{Ci1}  of Bochner's criterion for functions 
 is  useful to study  the almost periodicity of solutions of dynamical systems governed by a family of operators with a positive parameter. 
\end{remark}

\begin{proof}
\vskip 2 mm
{\bf i)} $\Longrightarrow$ {\bf iii)}. It is obvious by using the Bochner's criterion and the continuity of the restriction operator $R$.
\vskip 2 mm
{\bf iii)} $\Longrightarrow$ {\bf ii)}. 
Assume that $\ds \mathcal{H} :=\set{R(T_{p}u) }{p\in\Z}$  is relatively compact in $(B(\N,G), d_{\infty})$.
 It follows that  the set $u(\Z) = \{R(T_{p}u)(0) ;  p\in\Z\}$ is relatively compact in $G$ as the range of $\ds \mathcal{H}$ by the continuous evaluation map at $0$ from $B(\N, G)$ into $G$. First $\mathcal{H}$ is pointwise relatively compact since $\mathcal{H}(n)=u(\Z)$ for $n\in \N$.
 Second $\mathcal{H}\subset B_K(\N,G)$ since $R(T_pu)(\N) \subset u(\Z)$.
 We deduce that 
$\mathcal{H}$ is relatively compact in $B_K(\N,G)$ since $\mathcal{H}\subset B_K(\N,G)$
 and 
$B_K(\N,G)$ is closed in $B(\N,G)$ when $(G,d)$ is complete. 
Moreover the map $n\to T_ nu$ from $\N$ into $B(\Z,G)$ satisfies for all $n_1$, $n_2\in\N$
$$d(T_{n_1}u,T_{n_2}u) = \sup_{p\in \Z} d(T_{n_1}u(p),T_{n_2}u(p)) =  \sup_{p\in\Z} d(R(T_{p}u)(n_1),R(T_{p}u)(n_2)) .$$

From Proposition \ref{prop5} applied on the spaces $\mathcal{F}(\N,G_j)=B_K(\N,G_j)$ ($j=1,2$) where $G_1=B(\Z,G)$ and $G_2=G$
are complete metric  spaces, we deduce that
$\ds n\to T_nu \in B_K(\N,B(\Z,G))$, that is $\ds \set{T_nu}{n\in\N}$ is relatively compact in $B(\Z,G)$.
\vskip 2 mm
{\bf ii)} $\Longrightarrow$ {\bf i)}. For $p_1$, $p_2\geq0$, $\displaystyle d_{\infty}(T_{p_1}u,T_{p_2}u):= \sup_{n\in\Z}d(u(p_1+n),u(p_2+n))$.
Replacing $n$ by $n-p_1-p_2$ in the upper bound, we get $\displaystyle d_{\infty}(T_{p_1}u,T_{p_2}u) = d_{\infty}(T_{-p_1}u,T_{-p_2}u)$. 
From Lemma \ref{lem5}, it follows that the set $\{T_{p}u ; -p\in\N \}$ is relatively compact in the complete metric space $B(\Z,G)$ since $\{T_{p}u ; p\in\N \}$ is also one. Therefore the set $\{T_{p}u ; p\in\Z \}$ is relatively compact in $B(\Z,G)$ as the union of two relatively compact sets in $B(\Z,G)$. 
 According to Bochner's criterion, $u\in AP(\Z,X)$.
\end{proof}

Using Theorem \ref{th2}, we give a simple proof on the almost periodicity of an integral with a range relatively compact  of    a discrete dynamical system which is bounded.
\vskip 2 mm
Let $(G,d)$ be a complete metric space. If $f:G\to G$ is continuous map, the family $\set{f^n}{n\in\N}$ of iterates of $f$ is called {\it discrete dynamical system}. A discrete dynamical system is {\it bounded} if there exists $M\geq 1$ such that $\ds d(f^n(x),f^n(y))\leq M d(x,y)$ for all $n\in\N$ and $x$, $y\in G$.
An {\it integral} $u$ of a discrete dynamical system $\set{f^n}{n\in\N}$ is a sequence $u:\Z\to G$ such that  $f^n(u(p))=u(p+n)$ for all  $n\in\N$ and $p\in\Z$.  
The following result for which we provide a simple proof, thanks to Theorem \ref{th2}, is as follows:

\begin{example} 
\label{ex1}
Let $u$ be an integral $u$ of a bounded discrete dynamical system $\set{f^n}{n\in\N}$.
If $u(\Z)$ is relatively compact, then it  is almost periodic. Indeed, for $p_1$, $p_2\in\Z$ and $n\in\N$, we have 
\begin{equation*}
d(R(T_{p_1}u)(n),R(T_{p_2}u)(n))=d\left( f^n(u(p_{1}),f^n(u(p_{2})\right)\leq M d(u(p_1),u(p_2)) ,
\end{equation*}
 then $\ds \sup_{n\in\N}d(R(T_{p_1}u)(n),R(T_{p_2}u)(n))\leq M d(u(p_1),u(p_2))$. From Lemma \ref{lem5}, it follows that the set $\set{R(T_{p}u) }{p\in\Z}$  is relatively compact in  the complete metric space $(B(\N,G), d_{\infty})$ since $u(\Z)$ is also one in $(G,d)$. The conclusion results of Theorem \ref{th2}.
\end{example}

Proposition \ref{prop5} permits to give a simpler proof on the equivalence between the right and left  almost periodicity of a function defined on a group with values in a metric space.
\vskip 1 mm
Let $(G,\cdot)$ be a group (not necessary abelian), $(X,d)$ be a  complete metric space and $u:G\to X$ be a  bounded function.
For $a\in G$,  the (right) translated function $R_au$ is defined   by $R_{a}u(x) = u(x\cdot a)$ for  $x \in G$. Similarly we define the (left) translated function by $L_{a}u(x) = u(a\cdot x)$.
A bounded function $u:G\to X$ is said right (respectively left) almost periodic if the set $\set{R_{a}u}{a\in G}$ (respectively $\set{L_{a}u}{a\in G}$)  is relatively compact in $B(G,X)$.
 \vskip 1 mm
The following result can be found in \cite[Proposition 3, p. 118]{Za} for the case where $X$ is a Banach space.
The proof is analogous to that of implication iii) $\Longrightarrow$ ii) of Theorem \ref{th2}, by  using Proposition \ref{prop5}  with
$\ds\mathcal{H}=\set{R_{a}u}{a\in G}$ and $\ds d_{B(G,X)}(L_{a_1}u,L_{a_2}u) = \sup_{x\in X}d_{X}(R_{x}u(a_1),R_{x}u(a_2))$ for $a_1$, $a_2\in G$.

\begin{example} 
Let $(G,\cdot)$ be a group and $(X,d)$ a complete metric space. For $u:G\to X$, there is equivalence between right and left almost periodicity. 
\end{example}

\section{Continuity of Nemytskii operators}
\label{v}

Now we give necessary and sufficient conditions to obtain the continuity of Nemytskii operators (superposition operators) between subspaces of functions having a relatively compact range.
Throughout this section, $T$ is a nonempty set, $X$ and $Y$ are metric spaces and $f:T\times X\to Y$ is a map.
We consider respectively the 
subspaces $\mathcal{F}(T,X)$ and $\mathcal{F}(T,Y)$
  defined in Section \ref{i} satisfying assumptions (H1)-(H3).
From a map $f:T\times X\to Y$ we consider the Nemytskii operator of $f$
\begin{equation*}
\mathcal{N}_{f}:\mathcal{F}(T,X)\to \mathcal{F}(T,Y)
\end{equation*}
defined by 
\begin{equation*}
\mathcal{N}_{f}(u)=[t\to f(t,u(t))]   .
\end{equation*}

\begin{definition} 
\label{def1}
We denote by $\mathcal{F}_U(T\times X,Y)$ the set of functions $f:T\times X\to Y$ such that for all compact set $K\subset X$, the map $\tilde{f}_K:T\to C(K,Y)$ defined by  $\tilde{f}_K(t)=f(t,\cdot)$ for $t\in T$,
satisfies $\tilde{f}_K\in \mathcal{F}(T,C(K,Y))$.
\end{definition}

\begin{example} 
Here, we give some examples of of spaces $\mathcal{F}_U(T\times X,Y)$. Assume that the metric spaces $X$ and $Y$ are complete.
\begin{enumerate}
\item 
$f\in AP_U(\Z\times X,Y)$ if and only if for all compact set $K\subset X$, $\tilde{f}_K\in AP(\Z,C(K,Y))$ (notation of Definition \ref{def3}), which  is equivalent to
\begin{enumerate}
\item
the partial function $f(n,\cdot)$ is continuous for each $n\in\Z$,
\item
for all $\eps>0$, the set of $\eps$-almost periods of $\tilde{f}_K$ 
$$\mathcal{P}(\tilde{f}_K,\eps)=\set{p\in\Z}{\sup_{n\in\Z}\sup_{x\in K}d\left( f(n+p,x) ,f(n,x) \right)<\eps}$$ is relatively dense in $\Z$.
\end{enumerate}
\item
In the almost periodic case (Definition \ref{def2}), for a map $f:\R\times \Omega \to \R^n$ where $\Omega$ is open of $\R^n$,  Yoshizawa give a definition   of {\it almost periodicity in $t\in\R$ uniformly for $x\in \Omega$} in \cite[Definition 2.1, p. 5]{Yo}. With this definition, Yoshizawa proves that $t\to f(t,u(t))\in AP(\R,\R^n)$ if $u\in AP(\R,\R^n)$ such that $\text{cl}\left(u(\R)\right)\subset\Omega$ \cite[Therem 2.7, p. 16]{Yo}. According to Yoshizawa, $f$ is almost periodicity in $t\in\R$ uniformly for $x\in \Omega$ if and only if
\begin{enumerate}
\item
the function $f:\R\times \Omega\to \R^n$ is continuous,
\item
for all compact set $K\subset\Omega$, for all $\eps>0$, the set  $$\set{\tau\in\R}{\sup_{t\in\R}\sup_{x\in K} \norm{f(t+\tau,x) - f(t,x)}_{\R^n} <\eps} \quad\text{is relatively dense in }\R .$$
 \end{enumerate}
Using Lemma \ref{lem1}, the condition (a) of the Yoshizawa's definition is equivalent  to the function $\tilde{f}_{K}:\R\to C(K,G)$ is continuous for all compact set $K\subset \Omega$. Then (b) is equivalent to the the set of $\eps$-almost periods of $\tilde{f}_K$  is relatively dense in $\R$. It follows that the Yoshizawa's definition is equivalent to $\tilde{f}_K\in AP(\R,C(K,\R^n))$, which corresponds to Definition \ref{def1} of $f\in AP_U(\R\times \Omega,\R^n)$. This latter explanation is also provided in \cite[Lemma 3.3]{Bl-Ci-Ng-Pe}.
\vskip 1 mm
Unlike the approaches found in the literature for establishing the properties of the space $AP_U(\R\times \Omega,\R^n)$, Definition \ref{def1} allows these properties to be derived directly, without the need to construct proofs by drawing upon the corresponding properties of the space $AP(\R,G)$, since $f\in AP_U(\R\times \Omega,\R^n)$ is equivalent to $\tilde{f}_K\in AP(\R,C(K,\R^n))$ for each compact set $K\in \Omega$. More generally, this observation also applies to all spaces $\mathcal{F}(T\times X,Y)$, given that these spaces are characterized in terms of the spaces $\mathcal{F}(T,C(K,Y)$ for all compact $K\subset X$.
\item 
We deduce that $f\in AA_U(\R\times X,Y)$ if and only if for all compact set $K\subset X$, $\tilde{f}_K\in AA(\R,C(K,Y))$ (notation of Definition \ref{def4}), which  is equivalent to
\begin{enumerate}
\item
the map $f:T\times X\to Y$ is continuous (cf Lemma \ref{lem1}),
\item
for all compact set $K\subset X$ and  for all sequence of real numbers $(t_{k}^{\prime})_{k\in\N}$ there exists  a subsequence   $(t_{k})_{k\in\N}$ and  a function $g:\mathbb{R}\times K \to Y$ such that for all $t\in\R$, 
\begin{equation*}
\forall t\in\R,\ds\lim_{k\rightarrow +\infty}\sup_{x\in K} \parallel f(t+t_k,x) - g(t,x) \parallel =0 \, , \,
\lim_{k\rightarrow +\infty}\sup_{x\in K} \parallel g(t-t_k,x) - f(t,x) \parallel =0 .
\end{equation*}
\end{enumerate}
\end{enumerate}
\end{example}

A consequence of the main result in Section \ref{iii} is a characterization of $\mathcal{F}_U(T\times X,Y)$. This characterization is simpler to verify than the definition of this space, and it will be useful for studying the continuity of Nemytskii operators.

\begin{corollary} 
\label{th3}
The following assertions are equivalent.
\vskip2mm
{\bf i)} $f\in \mathcal{F}_U(T\times X,Y)$.
\vskip2mm
{\bf ii)} The map $\Phi:X\to \mathcal{F}(T,Y)$ defined by  $\Phi(x)=f(\cdot,x)$ for $x\in X$
is well-defined and continuous.  
\end{corollary}

\begin{proof}
Since $X$ and $\mathcal{F}(T,Y)$
are metric spaces, then ii) holds if and only if the restriction $\Phi_{/K}$ of $\Phi$ to each compact set $K\subset X$ is continuous, that is $\Phi_{/K}\in C(K,\mathcal{F}(T,Y))$. 
It remains to prove $\tilde{f}_K\in \mathcal{F}(T,C(K,Y)) \Leftrightarrow \Phi_{/K}\in C(K,\mathcal{F}(T,Y))$ for each compact set $K\subset X$.
Let $K$ be a compact set of $X$. Let us denote by $g:T\times K\to Y$ the restriction of $f$ to $T\times K$. By  Proposition \ref{cor1}, we obtain that $\overline{g}\in \mathcal{F}(T,C(K,Y)) \Leftrightarrow \underline{g}\in C(K,\mathcal{F}(T,Y))$. We conclude by remarking
$\overline{g}=\tilde{f}_K$ and $\underline{g}=\Phi_{/K}$.
\end{proof}

\begin{remark} 
\begin{enumerate}
\item
From the fact that a map between metric spaces is continuous if and only if it is continuous on every compact subset of its set of departure, we deduce that Condition ii) of Corollary \ref{th3} is equivalent to
\begin{enumerate}
\item
$\forall x\in X$, $f(.,x)\in \mathcal{F}(T,Y)$,
\item
for all compact set  $K\subset X$, the function $\underline{f}$ is uniformly continuous on $K$, that is
$\forall \varepsilon >0$, $\exists \delta >0$, such that
\begin{equation*}
\forall x _1, x_2\in K, \quad d_X(x _1,x _2)\leq\delta \Longrightarrow \sup_{t\in T}d_Y(f(t,x _1),f(t,x _2))\leq\varepsilon .
\end{equation*}
\end{enumerate}
\item
Condition ii) of Corollary \ref{th3} is simpler to verify than the definition of the space $\mathcal{F}_U(T\times X,Y)$ given in Definition \ref{def1}.
\end{enumerate}
\end{remark}

\begin{theorem} 
\label{prop3}
The following assertions are equivalent.
\vskip2mm
{\bf i)} The Nemytskii operator $\mathcal{N}_{f}$ of $f$ maps $\mathcal{F}(T,X)$ into $\mathcal{F}(T,Y)$ and $\mathcal{N}_{f}$ is continuous.
\vskip2mm
{\bf ii)} $f\in \mathcal{F}_U(T\times X,Y)$.
\end{theorem} 

To proof Theorem \ref{prop3} we use the following Lemma due to Schwartz (\cite{Sc1}, p. 109). The proof is similar to Heine's Theorem which asserts that a continuous function defined on a compact set is uniformly continuous.

\begin{lemma}
\label{lem2}
Let $(X,d_X)$
 and $(Y,d_Y)$ be two metric spaces. 
For a continuous function
 $\Psi:X\to Y$, 
for each compact subset $K$ of $X$, for all $\varepsilon >0$, there exists $\delta >0$
such that \[
\forall x_1\in {\bf K}, \forall x_2\in {\bf X} \text{ and } d_X( x _1 , x _2)\leq\delta \Longrightarrow d_Y( \Psi(x _1) , \Psi(x _2))\leq\varepsilon. 
\]
\end{lemma}

\begin{proof}
$i)\Longrightarrow ii)$. 
Assume that the $\mathcal{N}_{f} : \mathcal{F}(T,X) \to \mathcal{F}(T,Y)$ is continuous.
From Lemma \ref{lem8},
 the canonical injection $i:X\to \mathcal{F}(T,X)$ defined by $i(x)(t)=x$  for $x\in X$,  $t\in T$ is well-defined. 
 The canonical injection  $i$ is continuous and $\Phi = \mathcal{N}_{f}\circ i$,
 then the function $\Phi  : X \to \mathcal{F}(T,Y)$ is well-defined and continuous. From Corollary \ref{th3}, $f\in \mathcal{F}_U(T\times X,Y)$.
\vskip 2 mm
$ii)\Longrightarrow i)$. 
 \vskip2mm
\textbullet\
{\it We prove that $\mathcal{N}_{f}(u)\in \mathcal{F}(T,Y)$ for each $u\in \mathcal{F}(T,X)$.}
\vskip1mm
 Fix $u\in \mathcal{F}(T,X)$. 
The range of $u$ is relatively compact in $X$,
then there exists  a compact set $K_0$ of $X$ such that $u(T)\subset K_0$. 
By assumption $\tilde{f}_{K_0}\in \mathcal{F}(T,C(K_0,Y))$.
Let us denote $\tilde{u}$ the restriction of $u$  from $T$ to $K_0$.
From Lemma \ref{lem9}, it follows that $\tilde{u}\in\mathcal{F}(E,K_0)$.
Consider the map $F:T\to C(K_0,Y) \times K_0$ defined by $F:= ( \tilde{f}_{K_0} , \tilde{u} )$.
From (H2), it follows that $F\in\mathcal{F}(T,C(K_0,Y) \times K_0)$.
Let us denote by  $b : C(K_0,Y)\times K_0 \to Y$ the continuous function given by $b(v,y):=v(y)$.
From $\ds b\circ F = \mathcal{N}_{f}(u)$ and (H3),
 we deduce that $\mathcal{N}_{f}(u)\in \mathcal{F}(T,Y)$.
\vskip2mm
\textbullet\
{\it We prove that $\mathcal{N}_f$ is continuous on $\mathcal{F}(T,X)$.}
\vskip1mm
 Let us fix $u\in \mathcal{F}(T,X)$ and $\varepsilon>0$. 
The set $K:={\it cl(u(\R))}$ is a compact of $X$. By Corollary \ref{th3}, the function $\Phi:(X,d_X)\to(\mathcal{F}(T,Y)),d^Y_{\infty})$ is continuous defined by $\Phi(x)=f(\cdot,x)$.
From Lemma \ref{lem2}, we obtain the existence of $\delta>0$ such that for all $x _1\in K$,   $x_2\in X$, such that $d_X(x_1,x_2)\leq \delta$, then $d^Y_{\infty}(\Phi(x_1),\Phi(x_2)) \leq \varepsilon$.
When $v\in \mathcal{F}(T,X)$ satisfies $\ds d^X_{\infty}(u,v):=\sup_{t\in T} d_{X}(u(t),v(t)) \leq \delta$, we have $d_X(u(t),v(t))\leq\delta$  with $u(t)\in K$ and $v(t)\in X$. It follows that $\ds d^Y_{\infty}(\Phi(u(t)),\Phi(v(t))) :=  \sup_{s\in T}d^Y_{\infty}(\Phi(u(t))(s),\Phi(v(t))(s)) \leq \varepsilon$.
From  
$$d_Y\big(\mathcal{N}_f(u)(t) , \mathcal{N}_f(v)(t)\big) = d_{Y}(\Phi(u(t))(t),\Phi(v(t))(t))\leq d^Y_{\infty}(\Phi(u(t)),\Phi(v(t))) ,$$
 we deduce that $d_{Y}(\mathcal{N}_f(u)(t),\mathcal{N}_f(v)(t)) \leq \varepsilon$ for all $t\in T$. It follows that 
$\ds d^Y_{\infty}(\mathcal{N}_f(u),\mathcal{N}_f(v))$
$ := \sup_{t\in T}d_{Y}(\mathcal{N}_f(u)(t),\mathcal{N}_f(v)(t))\leq \varepsilon$, then $\mathcal{N}_f$ is continuous at  $u$.
\end{proof}

\begin{remark} 
\begin{enumerate}
\item
For almost periodic functions (Definition \ref{def2}), Theorem \ref{prop3} is stated and proved in 
\cite[Theorem 3.5 \& Theorem 3.12]{Bl-Ci-Ng-Pe} when $X$ and $Y$ are complete metric spaces. 
\item
In the particular case where $X$ and $Y$ are Banach spaces, 
Theorem \ref{prop3} is established in \cite[Theorem 8.4]{Bl-Ci-Ng-Pe} for 
the asymptotically almost periodic case (Definition \ref{def6})
 and in \cite[Theorem 9.6]{Bl-Ci-Ng-Pe} for the almost automorphic case (Definition \ref{def4}).  For the asymptotically almost periodic case the definition  of $AAP_U(\R\times X,Y)$ adopted is the one that corresponds to Definition \ref{def1} and for the almost automorphic case, the definition  of $AA_U(\R\times X,Y)$ adopted is the one that corresponds to the characterization given in ii) of Corollary \ref{th3}. 
\item
For almost periodic sequences (Definition \ref{def3}), Pennequin and Blot provided a sufficient condition for the continuity of the Nemytskii operator between spaces of almost periodic sequences in \cite[Proposition 2.2]{Bl-Pe}, in the case where $T=\mathbb{Z}$ and $X$ and $Y$ are finite-dimensional vector spaces.
This sufficient condition is the one that corresponds to definition \ref{def1}.
The proof of \cite[Proposition 2.2]{Bl-Pe} makes use of the Bohr compactification $b\Z$ of $\mathbb{Z}$, which allows for the characterization of almost periodic sequences in terms of continuous functions  on $b\Z$. 
For this reason, this proof cannot be extended to various spaces of almost-periodic-type sequences, unlike Theorem \ref{prop3}.
\end{enumerate}
\end{remark}

We give a few examples on Theorem \ref{prop3}. For the space $\mathcal{F}_U(T\times X,Y)$, we use the characterization given in Corollary \ref{th3}, which is simpler to verify.

\begin{example} 
Assume that the metric spaces $X$ and $Y$ are complete.
\begin{enumerate}
\item
Almost automorphic sequences (Definition \ref{def5}). 
\vskip 1 mm
The Nemytskii operator $\mathcal{N}_{f}$ of $f$ maps $AA(\Z,X)$ into $AA(\Z,Y)$ and $\mathcal{N}_{f}$ is continuous if and only if
\begin{enumerate}
\item
$\forall x\in X$, $f(.,x)\in AA(\Z,Y)$,
\item
for all compact set  $K\subset X$, $\forall \varepsilon >0$, $\exists \delta >0$, such that
\begin{equation*}
\forall x _1, x_2\in K, \quad d_X(x _1,x _2)\leq\delta \Longrightarrow \sup_{n\in \Z}d_Y(f(n,x _1),f(n,x _2))\leq\varepsilon .
\end{equation*}
\end{enumerate}
\item
Asymptotically almost periodic functions (Definition \ref{def6}). 
\vskip 1 mm
The Nemytskii operator $\mathcal{N}_{f}$ of $f$ maps $AAP(\R^+,X)$ into $AAP(\R^+,Y)$ and $\mathcal{N}_{f}$ is continuous if and only if
\begin{enumerate}
\item
$\forall x\in X$, $f(.,x)\in AAP(\R^+,Y)$,
\item
for all compact set  $K\subset X$, 
$\forall \varepsilon >0$, $\exists \delta >0$, such that
\begin{equation*}
\forall x _1, x_2\in K, \quad d_X(x _1,x _2)\leq\delta \Longrightarrow \sup_{t \geq 0}d_Y(f(t,x _1),f(t,x _2))\leq\varepsilon .
\end{equation*}
\end{enumerate}
\end{enumerate}
\end{example}

From Theorem \ref{prop3} we deduce the following results.

\begin{corollary}
\label{prop6}
Let 
$(X,d_X)$
 and $(Y,d_Y)$ be two  metric spaces. 
Let $F: X\to Y$ be a map.
The following assertions are equivalent.
\vskip2mm
{\bf i)} The Nemytskii operator $u\to F\circ u$ is continuous from $\mathcal{F}(T,X)$ into $\mathcal{F}(T,Y)$.
\vskip2mm
{\bf ii)} The map $F$ is continuous from $X$ into $Y$.
\end{corollary}

\begin{corollary}
\label{cor9}
Let 
$(X,\norm{\cdot}_X)$
 and $(Y,\norm{\cdot}_X)$  be two  Banach spaces. 
Let $A: T\to\mathcal{L}(X,Y)$ (space of bounded linear map) be a map.
The following assertions are equivalent.
\vskip2mm
{\bf i)} The Nemytskii operator $u\to \mathcal{A}u:=[t\to A(t)u(t)]$ is continuous from $\mathcal{F}(T,X)$ into $\mathcal{F}(T,Y)$.
\vskip2mm
{\bf ii)} For all $x\in X$, $[t\to A(t)x] \in \mathcal{F}(T,Y)$.
\end{corollary}

\begin{proof}[Proof of Corollary \ref{cor9}]
Condition ii) implies that  for all $x\in X$, $\ds \sup_{t\in T}\norm{A(t)x}_Y <+\infty$.
From uniform boundedness theorem, it follows that $\ds \sup_{t\in T}\norm{A(t)}_{\mathcal{L}(X,Y)} <+\infty$. 
Thus, condition ii) is equivalent to the characterization of $f\in \mathcal{F}_U(T\times X,Y)$ given in corollary \ref{th3}, with $f(t,x)=A(t)x$.
\end{proof}

\begin{remark} 
Given the continuity of the mapping $L_x : \mathcal{L}(X, Y) \to Y$ defined by $L_xM = Mx$, the fact that $A \in \mathcal{F}(T, \mathcal{L}(X, Y))$ implies condition ii).
Using the uniform boundedness theorem, one can prove the converse when $X$ and $Y$ are finite-dimensional.\end{remark}


\end{document}